\documentclass[11pt,a4paper]{article}
\usepackage[margin=24mm,top=26mm,bottom=25mm,headheight=15pt]{geometry}
\usepackage{amsmath,amssymb,amsthm,mathtools,microtype}
\usepackage{xcolor,fancyhdr,needspace}
\usepackage{tikz,caption}
\usepackage[numbers,square]{natbib}
\usetikzlibrary{arrows.meta}
\definecolor{ink}{HTML}{1C4559}
\usepackage[colorlinks=true,linkcolor=ink,citecolor=ink,urlcolor=ink,
pdfauthor={Tobias Harks and Joscha Prochno},
pdftitle={High-Dimensional Geometry and Smoothed Complexity of
Frank--Wolfe Dynamics}]{hyperref}
\newcommand{\doi}[1]{\href{https://doi.org/#1}{doi:\nolinkurl{#1}}}
\newtheorem{mainthm}{Theorem}

\newtheorem{lemma}{Lemma}[section]
\newtheorem{theorem}[lemma]{Theorem}
\newtheorem{prop}[lemma]{Proposition}
\newtheorem{corollary}[lemma]{Corollary}
\theoremstyle{remark}

\theoremstyle{definition}
\newtheorem{smootheddef}[lemma]{Definition}
\newtheorem*{example}{Example}
\newtheorem*{comparison}{Remark}
\newcommand{\R}{\mathbb R}
\newcommand{\B}{\mathbb B}
\newcommand{\Prob}{\mathbb P}
\newcommand{\E}{\mathbb E}
\newcommand{\norm}[1]{\lVert #1\rVert_2}
\newcommand{\ip}[2]{\langle #1,#2\rangle}
\newcommand{\op}[1]{\lVert #1\rVert_{\mathrm{op}}}
\newcommand{\id}{\operatorname{id}}
\DeclareMathOperator{\conv}{conv}
\DeclareMathOperator*{\argmin}{arg\,min}

\newcommand{\os}{\Omega}
\newcommand{\eps}{\varepsilon}
\allowdisplaybreaks[2]
\DeclareMathOperator{\dist}{dist}
\newcommand{\kap}{\kappa_{\mathrm{FW}}}

\begin{document}
\setlength{\abovedisplayskip}{7pt plus 2pt minus 3pt}
\setlength{\belowdisplayskip}{7pt plus 2pt minus 3pt}
\setlength{\abovedisplayshortskip}{3pt plus 2pt}
\setlength{\belowdisplayshortskip}{5pt plus 2pt minus 2pt}
\clubpenalty=6000
\widowpenalty=6000
\thispagestyle{plain}
\begin{center}
{\LARGE\bfseries High-Dimensional Geometry and\\[3pt]
Smoothed Complexity of Frank--Wolfe Dynamics}\\[9pt]
{\large Tobias Harks and Joscha Prochno}\\[5pt]
{\small Faculty of Computer Science and Mathematics, University of Passau, Germany}\\[2pt]
{\small\ttfamily
\href{mailto:tobias.harks@uni-passau.de}{tobias.harks@uni-passau.de}\qquad
\href{mailto:joscha.prochno@uni-passau.de}{joscha.prochno@uni-passau.de}}
\end{center}
\begin{abstract}
Let $K$ be the convex hull of $m$ points in $\R^d$. For a variational
inequality on $K$, each call to the Frank--Wolfe linear minimization oracle
can be implemented by comparing $m$ inner products.
How many calls suffice to attain a prescribed accuracy? For a strongly
monotone linear operator $x\mapsto Ax$ and step sizes $1/(k+1)$, the
distance of the $k$th iterate to the solution is at most $C/k$, uniformly
in the starting point and the choice of linear minimizers. The least
such $C$ can be arbitrarily large even for triangles of diameter one.

Motivated by this worst-case behavior, we study the smoothed
complexity of Frank--Wolfe dynamics. To this end, we fix $A$
before sampling and perturb $m\ge d+1$ arbitrary points in
the Euclidean unit ball by independent $N(0,\sigma^2\id_d/d)$
vectors, where $0<\sigma\le1$.
For fixed operator bounds and every deterministic choice of
the original points, with probability at least $1-\delta$ the
least such $C$ is bounded by a polynomial in $d,m,1/\sigma,1/\delta$
that is independent of these points. For symmetric $A$ the bound
is also polynomial in its condition number.

For the convex hull of the $m=\lceil\lambda d\rceil$ independent
$N(0,\id_d/d)$ columns of a matrix $X$, $\lambda>2$, we relate $C$
to a classical problem in asymptotic geometric analysis. With probability
at least $1-e^{-cd}$, $C$ has order $\sqrt d$ and is comparable to the
reciprocal of the Euclidean radius of the random section
$\B_1^m\cap\ker X$ of the crosspolytope. This radius is comparable to
the Gelfand number $c_{d+1}(\id:\ell_1^m\to\ell_2^m)$, the minimum
over central sections of codimension $d$.

On the same event every vertex oracle gives error of order $1/\sqrt k$
for $1\le k\le d$ and returns $\Theta(\min\{k,d\})$ distinct vertices
in every block of $k$ consecutive calls, for all $k\ge1$.
\end{abstract}
\begin{quotation}
\end{quotation}

\section{Introduction}\label{sec:intro}

The computational effort required by a first-order method for solving a
variational inequality (VI) with a monotone operator $F$, i.e., a method
using only evaluations of $F$ and no information on its derivatives, depends to a large
extent on the way the domain of the VI is given to us. Consider, e.g.,
the case where the domain $K$ is the convex hull of $m$ given points
$X_1,\ldots,X_m$ in $\R^d$.
Given the current iterate $x_k\in K$ and a step size $\gamma>0$,
a typical proximal step for solving the VI in the Euclidean
setting consists in solving the minimization problem
\[
  \min_{x\in K}\left\{
    \ip{F(x_k)}{x-x_k}
    +\frac{1}{2\gamma}\norm{x-x_k}^2
  \right\},
\]
where the quadratic term penalizes deviations from the current
iterate. By completing the square, we see that this amounts to
computing the Euclidean projection of $y:=x_k-\gamma F(x_k)$
onto $K$, i.e., to solving the convex quadratic program
\[
  \min_{p_i\ge0,\ \sum_{i=1}^m p_i=1}
       \left\|\sum_{i=1}^m p_i X_i-y\right\|_2^2.
\]
Since $\sum_{i=1}^m p_i=1$, translating the generators by $-y$
reduces the projection problem to that of finding the point of
minimum Euclidean norm in $\conv\{X_1-y,\ldots,X_m-y\}$
(see \citet*[p.~139]{DLHR}).
Now, the variational inequality we intend to solve may
itself amount to finding the point of $K$ closest to the
origin (for $F=\id_d$), in which
case a single evaluation of the proximity mapping at $y=0$
yields the Euclidean projection of the origin onto $K$ and
thus already solves the problem of interest. At the same time, $K$ is readily equipped with a
\emph{Linear Minimization Oracle} (LMO), a routine which,
given $u\in\R^d$, returns a minimizer of the linear form
$x\mapsto\ip{u}{x}$ over $K$. Such an oracle can be
implemented by a mapping $\operatorname{LMO}_K\colon\R^d\to K$
satisfying
\[
  \operatorname{LMO}_K(u)\in
  \argmin_{x\in K}\ip{u}{x}
  \qquad\text{for all }u\in\R^d.
\]
Indeed, in our setting it suffices to compute the $m$ inner
products $\ip{u}{X_i}$ and to return an $X_i$ corresponding
to the smallest of them.

For smooth convex minimization, i.e., the minimization of
a convex function with a Lipschitz continuous gradient
over a convex set, the classical method using an LMO
is the conditional gradient algorithm of \citet{FW56}, also called
the Frank--Wolfe (FW) algorithm (see \citet[p.~77]{WKP} and
\citet[p.~5]{PokBeyond}). For a VI with a monotone operator,
\citet[Theorem~1]{JuditskyNemirovski2016} use a Fenchel-type
representation of the operator, inspired by classical
Legendre--Fenchel duality, to construct a dual VI. Evaluating the
dual operator yields, as a byproduct, points of $K$ supplied by the LMO.
An accuracy certificate for the dual VI specifies how to weight these
points to obtain an approximate solution to the original VI.

We are interested in a particularly simple use of the LMO
for VIs with a monotone operator $F$. Given $x_k$, we call
the oracle with $u=F(x_k)$ and take for $x_{k+1}$ the
arithmetic mean of the answers to the first $k+1$ calls.
This is the FW method for VIs considered by \citet{Hough}
with step sizes $1/(k+1)$. For a strongly monotone linear
operator $F\colon x\mapsto Ax$ on a polytope $K$,
\citet[Theorem~1]{HarksFWrev} showed that
\begin{equation}\label{eq:harksFWrev}
                  \norm{x_k-x^*}\le \frac{C(K,A)}{k},\qquad k\ge1,
\end{equation}
where $x^*\in K$ is the solution to the VI and $C(K,A)\in(0,\infty)$ is
independent of the starting point and of the choice of minimizers
by the LMO. Consequently, for any prescribed accuracy $\eps>0$,
at most $\lceil C(K,A)/\eps\rceil$ calls to the LMO
suffice to obtain an iterate $x_k$ satisfying
$\norm{x_k-x^*}\leq\eps$.

Observe that the effort required by a call to the LMO in our example
can be bounded in terms of $m$ and $d$ alone. Indeed, it suffices to perform $O(md)$
arithmetic operations and $O(m)$ comparisons. The situation with the
\emph{number} of calls required to attain a prescribed accuracy is
quite different. Already for $A=\id_2$ and $K$ a triangle of diameter
one, the smallest admissible $C(K,A)$ can be arbitrarily large. Thus, the convergence estimate \eqref{eq:harksFWrev},
taken by itself, provides no uniform bound of the form
$C_0/\eps$ on the number of calls sufficient to attain
accuracy $\eps$, where $C_0\in(0,\infty)$ is an absolute constant,
even for this restricted family of problems.

This raises a natural question. To what extent does this
unfavorable worst-case behavior persist under small random
perturbations of the input data?
This is the question underlying \emph{smoothed analysis}, introduced
by \citet[pp.~385--386]{ST} in their study of the simplex method.
One of the main goals of the present paper is to investigate
the smoothed complexity of Frank--Wolfe dynamics and its
dependence on the geometry of the underlying domain $K$.
More precisely, we subject the generating points of $K$ to
small independent Gaussian perturbations, keeping the operator
fixed, and estimate the Frank--Wolfe constant of the resulting
problem, i.e., the least nonnegative constant
in~\eqref{eq:harksFWrev}.
For fixed bounds on the operator norm and a fixed positive
lower bound on the modulus of strong monotonicity, we obtain
a high-probability upper bound that is polynomial in the
dimension, the number of generating points, the reciprocal
of the perturbation magnitude and the reciprocal of the
failure probability, uniformly over all original configurations
in the Euclidean unit ball.
In the particular case of $m=\lceil\lambda d\rceil$ independent
$N(0,\id_d/d)$ points, $\lambda>2$ fixed, we determine the
order of the best possible constant, namely $\sqrt d$.

A particularly interesting aspect of our analysis is the connection
between the convergence of Frank--Wolfe dynamics and a classical
problem in asymptotic geometric analysis, namely that of estimating
the Euclidean radii of random sections of the crosspolytope (see, e.g., \citet{HKNPU2020}).
In this centered Gaussian model with $m=\lceil\lambda d\rceil$, we show
that, with high probability, the Frank--Wolfe
constant is comparable to the reciprocal of the Euclidean radius
of the section of the crosspolytope $\B_1^m$ by the kernel of the
matrix whose columns are the generating points of $K$. This radius, in turn, is comparable to the Gelfand number
$c_{d+1}(\id:\ell_1^m\to\ell_2^m)$, whose order of magnitude
was determined by \citet{GarnaevGluskin1984}, building on
earlier work of \citet{Kashin1977} (see also
\citet[Theorem~1.1 and the discussion following it]{FPRU}).

The geometry of this random section also provides information
on the trajectory of the algorithm. When the LMO returns vertices,
we estimate both the number of distinct vertices visited and the sum
of the squared visit counts in every block of consecutive calls.

We describe two applications in Section~\ref{sec:intro-apps} and
discuss related work in Section~\ref{sec:related}. In
Section~\ref{sec:smooth} we prove Theorem~\ref{main}.
Sections~\ref{sec:geometry} and~\ref{sec:sections} give deterministic
sufficient conditions for the estimates in Theorems~\ref{thm:gauss}
and~\ref{thm:windows}. In Section~\ref{sec:gauss} we verify these
conditions for Gaussian samples. Section~\ref{sec:radial} deals with
radial projections. Sections~\ref{sec:apps} and~\ref{sec:conclusion}
deal with the applications and open questions, respectively.

\subsection{The problem and the accuracy measure}

Let $K\subseteq \R^d$ be a convex body, i.e., a compact convex set with nonempty interior, and let $F:\R^d\to\R^d$,
$F(x):=Ax$ be the operator defined by the matrix $A\in\R^{d\times d}$. The VI associated with $F$ and the convex body $K$
is
\begin{equation*}\tag{VI}\label{vi}
  \text{Find } x^*\in K \colon\quad
  \ip{Ax^*}{x-x^*}\geq 0
  \quad\text{for all }x\in K.
\end{equation*}
Let us rephrase this variational problem in geometric parlance.
Recall that, for $u\in\R^d\setminus\{0\}$, the supporting hyperplane
of $K$ with outer normal vector $u$ is given by
\[
  H(K,u):=\big\{x\in\R^d:\ip{u}{x}=h_K(u)\big\},
\]
where $h_K(u):=\max_{x\in K}\ip{u}{x}$, $u\in\R^d$, denotes
the value of the support function of $K$ in the direction $u$.
In particular, a point $y\in K$ lies on this supporting hyperplane
if and only if $\ip{u}{y}=h_K(u)$, which, since
$K\subseteq H^-(K,u):=\{x\in\R^d:\ip{u}{x}\leq h_K(u)\}$,
is equivalent to requiring that
\[
  \ip{u}{x-y}\leq 0
  \qquad\text{for all }x\in K.
\]
Consequently, a point $x^*\in K$ solves \eqref{vi} if and only if
\[
  h_K(-Ax^*)=\ip{-Ax^*}{x^*}.
\]
Thus, whenever $Ax^*\neq 0$, we seek a point $x^*\in\partial K$
at which $-Ax^*$ is an outer normal vector to $K$.

We assume from now on that
\begin{equation}\label{op}
  S=\frac{A+A^\top}{2}\succeq\id_d
  \qquad \text{and}\qquad \op A\leq L,
  \quad L\geq 1.
\end{equation}
Here, $\succeq$ denotes the Loewner order on real symmetric matrices,
i.e., $B\succeq C$ if and only if $B-C$ is positive semidefinite. The first relation is just strong monotonicity of $F$ with modulus one,
the normalization being immaterial since multiplication of $A$ by a
positive scalar affects neither~\eqref{vi} nor the answers admissible
for the LMO. Note that $\ip{Ax}{x}=\ip{Sx}{x}\ge\norm{x}^2$, so that
the cosine of the angle between a nonzero $x$ and $Ax$ is at least
$1/L$. Existence of a solution follows by applying Brouwer's fixed
point theorem to $x\mapsto P_K(x-Ax)$, $P_K$ being Euclidean projection
onto $K$, and uniqueness follows from strong monotonicity. The same existence and uniqueness argument applies to every
nonempty compact convex set $K\subseteq\R^d$, even when $K$
has empty interior. We use \eqref{vi} and \eqref{fw} also in
this generality.

When $A=A^\top$, \eqref{vi} expresses the optimality condition for
minimizing $f(x)=\tfrac12\ip{Ax}{x}$ on $K$, in particular, for the
minimum norm problem when $A=\id_d$. For general $A$, we have $\nabla f(x)=Sx$ for all $x\in\R^d$.
Thus, the gradient of $f$ is independent of the skew-symmetric
part of $A$.
For every $A$ satisfying~\eqref{op}, \eqref{vi} says exactly that
$x^*$ is one of the answers the LMO can give when called with $Ax^*$.
We call $F_*:=\argmin_{y\in K}\ip{Ax^*}{y}$ the \emph{solution face}.
For $Ax^*\ne0$ it is cut out by the supporting hyperplane with outer
normal $-Ax^*$ passing through $x^*$. When $0\in K$, we have $x^*=0$
and $F_*=K$.

Given $x_0\in K$, the algorithm we are interested in proceeds as follows.
At each iteration, the LMO selects a point $v_k\in K$ at which the linear
functional $v\mapsto\ip{F(x_k)}{v}$ attains its minimum over $K$.
The next iterate is then obtained by moving a fraction $\gamma_k$
of the way from $x_k$ towards $v_k$.
Formally, the algorithm is described by
\begin{equation*}\tag{FW}\label{fw}
 v_k\in\argmin_{v\in K}\ip{F(x_k)}{v},\qquad
 x_{k+1}=(1-\gamma_k)x_k+\gamma_k v_k,\qquad
 \gamma_k=\frac1{k+1},\quad k\ge0.
\end{equation*}
The LMO may select any minimizer, using the entire input and all past
calls. We call it a \emph{vertex oracle} if it always returns a vertex of $K$.

For a trajectory $\mathbf x=(x_k)_{k\ge0}$ of~\eqref{fw} set
\begin{equation}\label{eq:kappa}
 \kappa(\mathbf x):=\sup_{k\ge1}k\norm{x_k-x^*}
 \qquad\text{and}\qquad
 \kappa_{\mathrm{FW}}(K,A):=\sup_{\mathbf x}\kappa(\mathbf x),
\end{equation}
the second supremum being taken over all trajectories, including all
initial points. Thus $\kap(K,A)$, which we call the \emph{Frank--Wolfe constant},
is the least nonnegative constant for which~\eqref{eq:harksFWrev}
holds for every trajectory. We set $\kap(K,A)=+\infty$ if no
finite constant suffices. In the case of a polytope, the finiteness result of
\citet[Theorem~1]{HarksFWrev} applies, since the derivative
$DF(x^*)=A$ is coercive, i.e., there exists a constant $c\in(0,\infty)$
such that
\[
  \ip{Ax}{x}\geq c\norm{x}^2
  \qquad\text{for all }x\in\R^d.
\]
Indeed, as mentioned above, by \eqref{op}, we have
$\ip{Ax}{x}=\ip{Sx}{x}\geq\norm{x}^2$ for all $x\in\R^d$,
so that coercivity holds with $c=1$ and, in particular, in
all directions parallel to $F_*$.

The particular step sizes in~\eqref{fw} allow for an equivalent
description of the quantity to be estimated. Indeed, multiplying
the recurrence by $k+1$ and summing, we get
\[
  x_k=\frac1k\sum_{j=0}^{k-1}v_j\qquad\text{and}\qquad
  k(x_k-x^*)=\sum_{j=0}^{k-1}(v_j-x^*)\qquad(k\ge1).
\]
Consequently, bounding $\kap(K,A)$ amounts to bounding the partial
sums of the vectors $v_j-x^*$. Setting $z_k=kx_k$ and observing that
for $k\ge1$ the linear forms given by $Az_k$ and $Ax_k$ have the
same minimizers, we arrive at the greedy recursion
\[
 z_0=0,\qquad v_k\in\argmin_{v\in K}\ip{Az_k}{v},\qquad
 z_{k+1}=z_k+v_k,\qquad k\ge0.
\]
Note that at $z_0=0$ this recursion allows any $v_0\in K$. When
$0\in K$, every such choice is implementable in~\eqref{fw} by setting
$x_0=0$, so that the two descriptions are equivalent and
\begin{equation}\label{sums}
 z_k=kx_k=\sum_{j=0}^{k-1}v_j\qquad\text{and}\qquad
 \kappa(\mathbf x)=\sup_{k\ge1}\norm{z_k}.
\end{equation}
In this case $\kap(K,A)$ is exactly the best \emph{cycling bound},
i.e., a bound on the norms of the states $z_k$ uniform in time and
in the choices of the minimizers. No periodicity is implied by this
terminology.

\medskip
\noindent\begin{minipage}{\linewidth}
Figure~\ref{fig:polygon} illustrates two successive iterations of~\eqref{fw}.
We start at $x_0=0$. Since $F(x_0)=0$, every point of $K$ is a
minimizer in the first call to the LMO. We choose $v_0=(3,0)$ and
thus obtain $x_1=v_0$. The vectors specifying the linear forms in
the two subsequent calls are $Az_1=Ax_1$ and $Az_2=2Ax_2$.
\par\medskip
\captionsetup{type=figure,font=small,labelfont=bf,labelsep=period,skip=6pt}
\centering
\begingroup
\definecolor{fwedge}{HTML}{2B5265}
\definecolor{fwface}{HTML}{EBF3F4}
\definecolor{fwstep}{HTML}{006E70}
\definecolor{fwvertex}{HTML}{AC4B1D}
\definecolor{fwguide}{HTML}{6C808A}
\begin{tikzpicture}[
  x=8.6mm,y=8.6mm,line join=round,line cap=round,
  every node/.style={font=\small,inner sep=2pt},
  boundary/.style={draw=fwedge,fill=fwface,line width=.85pt},
  supporting/.style={draw=fwvertex,line width=.85pt,dash pattern=on 4pt off 2.2pt},
  normal/.style={draw=fwguide,line width=.55pt,dash pattern=on 1.2pt off 1.65pt},
  pathrest/.style={draw=fwstep,line width=.8pt},
  update/.style={draw=fwstep,line width=1.65pt,-{Stealth[length=2.35mm,width=1.9mm]},shorten >=3pt},
  current/.style={circle,draw=white,fill=fwedge,line width=.55pt,inner sep=0pt,minimum size=5.8pt},
  oracle/.style={circle,draw=white,fill=fwvertex,line width=.55pt,inner sep=0pt,minimum size=6.4pt},
  iterate/.style={circle,draw=white,fill=fwstep,line width=.55pt,inner sep=0pt,minimum size=6.4pt},
  origin/.style={circle,draw=black,fill=white,line width=.8pt,inner sep=0pt,minimum size=4pt}
]
\foreach \panel/\offset in {1/0,2/8.40}{
 \begin{scope}[shift={(\offset,0)}]
  \coordinate (A) at (3,0);
  \coordinate (B) at (-3,2);
  \coordinate (C) at (-2,-2);
  \coordinate (P) at (0,1);
  \coordinate (Q) at ({-2/3},0);
  \path[boundary] (B)--(.5,2.45)--(A)--(1.6,-1.3)--(C)--(-2.65,-.50)--cycle;
  \node[text=fwedge] at (1.32,1.13) {$K$};
  \ifnum\panel=1
    \draw[supporting] (-3.82,-1.28)--(-2.8,2.8);
    \draw[normal] ({-56/17},{14/17})--(0,0);
    \draw[fwguide,-{Stealth[length=2mm]},line width=.75pt] (0,0)--(3,-.75) node[right] {$Ax_1$};
    \begin{scope}[shift={({-56/17},{14/17})},rotate=-14.036243]
      \draw[fwguide,line width=.5pt] (0,.18)--(.18,.18)--(.18,0);
    \end{scope}
    \draw[pathrest] (P)--(B);
    \draw[update] (A)--(P);
    \node[oracle] at (B) {};
    \node[above left=1.6pt,text=fwvertex] at (B) {$v_1$};
    \node[current] at (A) {};
    \node[right=2pt,text=fwedge] at (A) {$x_1$};
    \node[iterate] at (P) {};
    \node[above=2pt,text=fwstep] at (P) {$x_2$};
    \node[origin] at (0,0) {};
    \node[below=2.2pt] at (0,0) {$0$};
    \node at (0,-3.39) {$x_1=v_0,\qquad x_2=\tfrac12(v_0+v_1)$};
  \else
    \draw[supporting] (-3,-1.75)--(1.7,-2.925);
    \draw[normal] ({-10/17},{-40/17})--(0,0);
    \draw[fwguide,-{Stealth[length=2mm]},line width=.75pt] (0,0)--(.5,2) node[left=1pt] {$2Ax_2$};
    \begin{scope}[shift={({-10/17},{-40/17})},rotate=-14.036243]
      \draw[fwguide,line width=.5pt] (0,.18)--(.18,.18)--(.18,0);
    \end{scope}
    \draw[pathrest] (Q)--(C);
    \draw[update] (P)--(Q);
    \node[oracle] at (C) {};
    \node[below left=1.8pt,text=fwvertex] at (C) {$v_2$};
    \node[current] at (P) {};
    \node[left=2pt,text=fwedge] at (P) {$x_2$};
    \node[iterate] at (Q) {};
    \node[left=2.3pt,text=fwstep] at (Q) {$x_3$};
    \node[origin] at (0,0) {};
    \node[right=3.4pt] at (0,0) {$0$};
    \node at (0,-3.39) {$x_3=\tfrac13(v_0+v_1+v_2)$};
  \fi
 \end{scope}
}
\end{tikzpicture}%
\endgroup
\par\small

\caption{Two steps of~\eqref{fw} for $A(x,y)=(x+y/4,y-x/4)$. Starting
at $x_0=0$, we choose $v_0=(3,0)$. The dashed lines support $K$ at
$v_1=(-3,2)$ and $v_2=(-2,-2)$, respectively. The new iterate is the
average of all points chosen so far.}
\label{fig:polygon}
\end{minipage}\par\medskip

\subsection{Perturbation of the data}\label{sec:questions}

An immediate consequence of~\eqref{eq:kappa} is that, given an upper
bound $C\in(0,\infty)$ on $\kap(K,A)$, we can guarantee $\norm{x_k-x^*}\le\eps$
by making $\lceil C/\eps\rceil$ calls to the LMO. In order to see
what is involved in obtaining such a bound, consider the following
example. We give the calculation in Section~\ref{sec:smooth}.

\begin{example}[Triangles of diameter one]
For an integer $n\ge4$ let $h=1/(8\sqrt n)$ and consider the triangle
\[
 K_n=\conv\{(-1/2,h),(1/2,h),(1/4,-h)\}.
\]
The diameter of $K_n$ is one and the origin is in its interior.
Set $A=\id_2$ and $x_0=(0,h)$. The first answer of the LMO is
$(1/4,-h)$, and the next $n-1$ answers are alternately $(-1/2,h)$
and $(1/2,h)$. Thus
\[
 x_k=\left(\frac{(-1)^{k+1}}{4k},\left(1-\frac2k\right)h\right)
 \quad\text{and}\quad
 \norm{x_k}>\frac h2=:\eps_n\qquad(1\le k\le n).
\]
It follows that $\kap(K_n,\id_2)\ge n\eps_n=\sqrt n/16$. In fact,
the first $n=1/(256\eps_n^2)$ calls all fail to produce an approximate
solution of accuracy $\eps_n$.
\par\medskip
\noindent\begin{minipage}{\linewidth}
\captionsetup{type=figure,font=small,labelfont=bf,
  labelsep=period,skip=5pt}
\centering

\definecolor{fwstep}{HTML}{006E70}%
\definecolor{fwvertex}{HTML}{AC4B1D}%

\begin{tikzpicture}[
  x=9mm,y=9mm,line join=round,line cap=round,
  every node/.style={font=\small,inner sep=2pt},
  point/.style={circle,draw=white,line width=.5pt,
    inner sep=0pt,minimum size=5.5pt},
  arrow/.style={-{Stealth[length=2mm,width=1.5mm]},
    shorten >=3pt}
]
  \coordinate (L) at (-8,1);
  \coordinate (R) at (8,1);
  \coordinate (x0) at (0,1);
  \coordinate (x1) at (4,-1);
  \coordinate (x2) at (-2,0);
  \coordinate (x3) at ({4/3},{1/3});
  \coordinate (x4) at (-1,.5);

  \filldraw[fill=ink!6,draw=ink,line width=.85pt]
    (L)--(R)--(x1)--cycle;
  \node[text=ink] at (5.35,.17) {$K_4$};

  \filldraw[fill=fwvertex!13,draw=fwvertex,line width=.7pt]
    (0,0) circle[radius=4.5mm];

  \draw[arrow,ink,dashed,line width=.9pt] (x0)--(x1);
  \foreach \i/\j in {1/2,2/3,3/4}
    \draw[arrow,fwstep,line width=1.1pt] (x\i)--(x\j);

  \foreach \p in {L,R,x1}
    \node[point,fill=fwvertex] at (\p) {};

  \node[point,fill=ink] at (x0) {};

  \foreach \i in {2,3,4}
    \node[point,fill=fwstep] at (x\i) {};

  \node[above right=1pt,text=fwvertex] at (L)
    {$v_1=v_3=(-\tfrac12,h)$};
  \node[above left=1pt,text=fwvertex] at (R)
    {$v_2=(\tfrac12,h)$};
  \node[above=2pt,text=ink] at (x0)
    {$x_0=(0,h)$};
  \node[below=2pt,text=fwvertex] at (x1)
    {$x_1=v_0=(\tfrac14,-h)$};
  \node[below left=1pt,text=fwstep] at (x2) {$x_2$};
  \node[right=2pt,yshift=2pt,text=fwstep] at (x3) {$x_3$};
  \node[left=2pt,text=fwstep] at (x4) {$x_4$};

  \draw[thin,gray] (0,0)--(0,-1.05)
    node[below,black] {$x^*=0$};
  \filldraw[fill=white,draw=black,line width=.7pt]
    (0,0) circle[radius=1.7pt];
\end{tikzpicture}
\par
\caption{The first four Frank--Wolfe steps on $K_4$ with $h=1/16$,
drawn to scale. The dashed arrow from $x_0$ to $x_1$ passes through
the later iterate $x_3$. Each of the next three steps crosses the
disk of radius $\eps_4=1/32$ centered at the origin, yet all four
iterates $x_1,\ldots,x_4$ lie outside it.}
\label{fig:triangle-example}
\end{minipage}
\end{example}

The height of $K_n$ is $4\eps_n$. Thus, to obtain an arbitrarily
large FW constant in this example, we have specified the generating
points with arbitrarily high precision. We now allow the original
points to be chosen arbitrarily and perturb each of them independently.

More precisely, let $\bar X_1,\ldots,\bar X_m$, $m\ge d+1$, be arbitrary
points of the Euclidean unit ball $\B_2^d$. Given $0<\sigma\le1$, we set
\begin{equation}\label{noise}
 X_i=\bar X_i+\frac{\sigma}{\sqrt d}g_i,\qquad
 g_1,\ldots,g_m\ \text{independent }N(0,\id_d),\qquad
 K=\conv\{X_1,\ldots,X_m\}.
\end{equation}
Thus $\E\norm{X_i-\bar X_i}^2=\sigma^2$.
Given a deterministic matrix $A\in\R^{d\times d}$ satisfying
\eqref{op}, our aim is to obtain a high-probability upper bound
on the Frank--Wolfe constant $\kap(K,A)$ associated with the
variational inequality~\eqref{vi} on the random polytope $K$.
The randomization takes place once, prior to the first call to
the LMO. All calls refer to the same realization of $K$.
Note that we cannot assume that $0\in K$. For example, with
all $\bar X_i$ equal to the same unit vector and $d,m$ fixed,
the probability of this event goes to zero with $\sigma$.

Adapting to our situation the terminology of \citet[Definition~1.1]{RS}, we arrive at the following definition.

\begin{smootheddef}[Probabilistic polynomial smoothed complexity]\label{def:smoothed}
Fix $L\geq 1$. Let $T(K,A)$ be a nonnegative quantity such that,
for every $d\geq 1$ and every fixed $A\in\R^{d \times d}$ satisfying~\eqref{op},
the map $K\mapsto T(K,A)$ is Borel measurable on the space of
convex bodies in $\R^d$ endowed with the Hausdorff metric.
In the model~\eqref{noise}, we say that $T$ has
\emph{probabilistic polynomial smoothed complexity} if there exists
a polynomial $p_L\colon [1,\infty)^4\to[0,\infty)$ such that for every $d\geq 1$, $m\geq d+1$,
$0<\sigma\leq 1$, $0<\delta<1$ and every deterministic $A$
satisfying~\eqref{op},
\[
 \sup_{\bar X_1,\ldots,\bar X_m\in\B_2^d}
 \Prob\!\left\{T(K,A)>p_L(d,m,1/\sigma,1/\delta)\right\}
 \leq\delta .
\]
\end{smootheddef}

The supremum in the above definition is taken over all deterministic
configurations $(\bar X_1,\ldots,\bar X_m)$ satisfying
$\lVert\bar X_i\rVert_2\leq 1$ for each $i=1,\ldots,m$,
and the probability refers solely to the random perturbations
in~\eqref{noise}.
The quantity $T$ we are interested in is $\kap(K,A)$.\footnote{Fix $A$
satisfying~\eqref{op} and let $K_n\to K$ in the Hausdorff metric
on nonempty compact convex sets. All these sets lie in a common
ball, and each $y\in K$ is the limit of some $y_n\in K_n$.
Every accumulation point of the solutions belongs to $K$ and,
by passage to the limit in~\eqref{vi}, solves the limiting VI.
Uniqueness gives $x^*(K_n)\to x^*(K)$. The same approximation
argument for each oracle call shows that limits of admissible
finite trajectories are admissible. For a fixed horizon $N$,
take maximizing trajectories along a subsequence realizing the
limsup and pass to a convergent subsequence. Thus the maximum
of $k\norm{x_k-x^*}$ over all runs and $1\le k\le N$ is upper
semicontinuous in $K$. Its supremum over $N$ is Borel measurable.}
By Markov's inequality, a polynomial upper bound on the expectation,
uniform in the original data, would imply the required probability
estimate. The converse need not hold (cf.\ \citet[Section~1.2]{RT}).

\Needspace{17\baselineskip}
\subsection{Main results}\label{sec:perspective}

Our first result gives an explicit high-probability upper bound on
the FW constant for the random polytope $K$ obtained as the convex
hull of the perturbed points $X_1,\ldots,X_m$ in~\eqref{noise}.
The bound is uniform over all deterministic configurations of the
original points $\bar X_1,\ldots,\bar X_m\in\B_2^d$.

\begin{mainthm}[Smoothed complexity]\label{main}
Fix a deterministic $A$ satisfying~\eqref{op} and let $K$ be given by~\eqref{noise}.
Write $\rho(L):=\arcsin(1/L)/\pi$ and $q_L:=1/\rho(L)$.
For $0<\delta<1$ put
\[
 R:=2+4\sqrt{1+\frac{\log(3m/\delta)}{d}}\qquad\text{and}\qquad
 t:=\frac{\sigma\delta}{54Rm\sqrt d}.
\]
Define
\[
 P:=\begin{cases}
 16R L^{11/2}t^{-2} &:\, A=A^\top,\\
 R(32L^4t^{-2})^{q_L+1} &:\, A\ne A^\top .
 \end{cases}
\]
Then the FW constant satisfies
\begin{equation}\label{smoothrate}
 \sup_{\bar X_1,\ldots,\bar X_m\in\B_2^d}
 \Prob\{\kap(K,A)>P\}\le\delta .
\end{equation}
\end{mainthm}

In other words, except for a set of realizations of probability at most
$\delta$, $\lceil P/\eps\rceil$ calls to the LMO suffice to get and
subsequently maintain accuracy $\eps$, simultaneously for all
$\eps>0$, all starting points and all choices of minimizers.

Let us briefly explain why Theorem~\ref{main} implies that the
FW constant $\kap(K,A)$ has probabilistic polynomial smoothed
complexity for every fixed $L\geq 1$.
Indeed, since $1+\log u\leq u$ for $u\geq 1$, we have
\[
 R\leq 9\sqrt{\frac{m}{\delta}}
 \qquad\text{and hence}\qquad
 t^{-2}\leq C\frac{dm^3}{\sigma^2\delta^3}
\]
for some absolute constant $C\in(0,\infty)$.
Consequently, in both cases in the definition of $P$, we obtain
\[
 P\leq C_L\frac{m}{\delta}
 \left(\frac{dm^3}{\sigma^2\delta^3}\right)^{\lceil q_L+1\rceil},
\]
where $C_L\in(0,\infty)$ depends only on $L$.
The right-hand side is a polynomial in $d$, $m$, $1/\sigma$
and $1/\delta$, as required by Definition~\ref{def:smoothed}. In the symmetric case, we can say even more. By scaling $A$ by a
positive constant, we may assume that its smallest eigenvalue equals
one and take $L$ to be the condition number of $A$. Since
$L^{11/2}\leq L^6$, the expression for $P$ in the symmetric case
admits a majorant that is polynomial in the condition number as well.

Let us now take a closer look at the dependence of our bounds on
the dimension $d$. Suppose $m=\lceil\lambda d\rceil$ and fix $\lambda>1$, $L$, $\sigma$ and
$\delta$. Then $R$ stays bounded and $t^{-2}$ is of order $d^3$. Thus,
for arbitrary centers in $\B_2^d$, Theorem~\ref{main} gives a bound of
order $d^3$ for symmetric $A$ and $d^{3q_L+3}$ otherwise.
Since $\arcsin(1/L)\ge 1/L$, the latter exponent is at most $3\pi L+3$.

To the best of our knowledge, this is the first polynomial smoothed
bound on the constant in the $1/k$ distance estimate for FW applied
to strongly monotone linear VIs under Gaussian perturbations of
the generating points. A feature of the bound is that we need
information on the geometry of $K$ only at the solution face. For
quadratic minimization with the step sizes in~\eqref{fw} this
implements a suggestion of \citet[pp.~276--277]{RS}
to bypass global measures of conditioning. The corresponding question
for the linear convergence rate of away-step methods remains open.

\begin{comparison}[Vertex--facet distance]\hypertarget{rem:conditioning}{}
Let $\operatorname{vf}(K)$ denote the minimum distance of a vertex
of $K$ from the affine hull of a facet not containing it. For the
convex hull of $3d$ independent $N(0,\id_d/d)$ points one has, with
probability bounded away from zero as $d$ increases,
\[
 \operatorname{vf}(K)\le e^{-cd}
 \qquad\text{and}\qquad
 c_L\sqrt d\le\kap(K,A)\le C_L\sqrt d .
\]
Indeed, apply the result of \citet[Theorem~1.3]{RS} to $3d+1$ standard
Gaussian
points and rescale by $1/\sqrt d$. On the event of an exponentially
small distance, fix a minimizing vertex and facet. The latter has
$d$ vertices almost surely. Deleting a point at random, uniformly
over the $3d+1$ points, preserves all $d+1$ points in question with
probability $2d/(3d+1)$. The remaining sample has the required
distribution, and the second estimate fails with exponentially small
probability by Theorem~\ref{thm:gauss} below.
\end{comparison}

\paragraph{The case of a Gaussian polytope.}

Fix $\lambda>2$ and set $m:=\lceil\lambda d\rceil$.
In the model~\eqref{noise}, we now take $\sigma=1$ and
$\bar X_i=0\in\R^d$ for every $i\in\{1,\ldots,m\}$.
The reason for the restriction $\lambda>2$ is that, by the
formula of \citet[Eq.~(1)]{Wendel},
\[
 \Prob\{0\notin K\}=2^{1-m}\sum_{j=0}^{d-1}\binom{m-1}{j},
\]
which is exponentially small in $d$.
Since $F(0)=0$, the origin is the unique solution
of~\eqref{vi} whenever it belongs to $K$.

For these centered Gaussian polytopes, the bounds following
Theorem~\ref{main} can be sharpened considerably. Our next
result shows that, with probability exponentially close to one
in $d$, the FW constant $\kap(K,A)$ is of order $\sqrt d$ for
both symmetric and nonsymmetric $A$. Moreover, it reveals two
distinct regimes in the dependence of the error on the number
of calls to the LMO. For every run of~\eqref{fw}, the distance
to the solution after $k$ calls is bounded from above by a
constant multiple of $k^{-1/2}$ for $1\leq k\leq d$ and of
$\sqrt d/k$ for $k\geq d$. For every vertex oracle, the former
bound is sharp up to a constant factor throughout the entire
range $1\leq k\leq d$.

In the sequel $c,C$ denote positive constants which can vary
from one occurrence to the next.

\Needspace{13\baselineskip}
\begin{mainthm}[Gaussian polytopes]\label{thm:gauss}
Fix $\lambda>2$ and $L\ge1$. Let $X_1,\ldots,X_m\in\R^d$ be independent $N(0,\id_d/d)$
vectors with $m=\lceil\lambda d\rceil$, set $K=\conv\{X_1,\ldots,X_m\}$ and let
$A\in\R^{d\times d}$ be deterministic and satisfy \eqref{op}. Then there are constants $c,C\in(0,\infty)$
depending only on $\lambda,L$ such that, for all sufficiently large $d$, with
probability at least $1-e^{-cd}$, the origin is in the interior of $K$ and every run
$\mathbf{x}=(x_k)_{k\ge0}$ of \eqref{fw} for $F(x)=Ax$
and $\gamma_k=1/(k+1)$ satisfies
\begin{equation}\label{rate}
 \norm{x_k}\le C\min\left\{k^{-1/2},\frac{\sqrt d}{k}\right\}
 \qquad(k\ge1).
\end{equation}
On the same event, every such run $\mathbf{x}$ with a
vertex oracle satisfies
\[
 \norm{x_k}\ge c k^{-1/2}\quad(1\le k\le d)
 \qquad\text{and}\qquad
 c\sqrt d\le\kappa(\mathbf x)\le\kappa_{\mathrm{FW}}(K,A)\le C\sqrt d .
\]
\end{mainthm}

At $k=d$ the bounds in~\eqref{rate} coincide and $d\norm{x_d}\ge c\sqrt d$
for every vertex oracle. Thus $d$ calls suffice to attain, up to a constant
factor, the supremum in~\eqref{eq:kappa}. The restriction to vertex oracles
in the lower bound is essential. For $x_0=0$ an arbitrary LMO can keep
returning zero.

\paragraph{Information supplied by the LMO -- random sections of the
crosspolytope and Gelfand~numbers.}
To understand the geometric origin of the lower bound of order
$\sqrt d$ for the FW constant $\kap(K,A)$ in
Theorem~\ref{thm:gauss}, recall that, after $k$ calls to a vertex
oracle, the iterate $x_k$ is the arithmetic mean of the $k$ vertices
returned by the oracle. This naturally leads us to ask how well
the origin can be approximated by a convex combination of at most
$k$ of the points $X_1,\ldots,X_m$. To this end, write
\[
 X=[X_1\,\cdots\,X_m]\in\R^{d\times m},\qquad
 K=X\Delta_{m-1},\qquad
 \Delta_{m-1}=\Big\{p\in\R_+^m:\sum_{i=1}^m p_i=1\Big\}.
\]
Let us first consider exact representations of the origin.
Suppose that $0\in K$ and let $p\in\Delta_{m-1}$ be arbitrary
such that $Xp=0$.
On one hand, $p$ belongs to the section of the $\ell_1$-unit ball
$\B_1^m$ by $\ker X$. On the other hand, if $p$ has at most $k$
nonzero entries, then $1\le\sqrt k\norm p$. Consequently,
\[
 \frac1{\sqrt k}\le\norm{p}\le
 w(X):=\sup\big\{\norm{b}:b\in\B_1^m\cap\ker X\big\}.
\]
Thus every representation of zero uses at least $w(X)^{-2}$ points.
For a simplex one can use the uniqueness of the representation of
its barycenter (cf.\ \citet[Proposition~2]{HarksFWrev}). Here the bound
applies simultaneously to all representations of zero.

Now $\ker X$ is uniformly distributed on the Grassmannian manifold of
$(m-d)$-dimensional subspaces of $\R^m$. The smallest possible radius
of a section of $\B_1^m$ of codimension $d$ is the Gelfand number
\begin{equation}\label{gelfand}
 c_{d+1}(\id:\ell_1^m\to\ell_2^m)
 =\inf_{\operatorname{codim} E\le d}\ \sup_{b\in\B_1^m\cap E}\norm b .
\end{equation}
It turns out that the radius of the random section is, up to a constant
factor, as small as possible and that its reciprocal gives the order
of the FW constant. Specifically, under the assumptions of
Theorem~\ref{thm:gauss}, with probability at least $1-e^{-cd}$, for
every trajectory $\mathbf x$ generated by a vertex oracle one has
\begin{equation}\label{final-width}
 \kappa(\mathbf x)\asymp_{\lambda,L}\kappa_{\mathrm{FW}}(K,A)
 \asymp_{\lambda,L} \frac1{w(X)}
 \asymp_\lambda \frac1{c_{d+1}(\id:\ell_1^m\to\ell_2^m)}
 \asymp_\lambda \sqrt d.
\end{equation}
Here and below $\asymp$ stands for equality up to positive constant
factors which can depend only on the parameters indicated by the
subscripts. The last two relations follow from estimates on sections
of $\B_1^m$. For the first two, Proposition~\ref{prop:width}
uses a bound on the Euclidean norm of a vector of coefficients in
terms of its $\ell_1$-norm and the norm of its image under $X$.
It allows us both to pass from exact to approximate representations
of zero and to bound the multiplicities with which the columns of $X$
enter a sum of given norm.

The comparison with $1/w(X)$ in~\eqref{final-width} need not hold for
arbitrary polytopes. For instance, let $X^{(n)}$ have as columns
the three vertices of $K_n$ in Section~\ref{sec:questions}, in the given
order. Then
\[
 \ker X^{(n)}=\operatorname{span}\{(3,1,4)\},\qquad
 w(X^{(n)})=\frac{\sqrt{26}}8,\qquad
 \kap(K_n,\id_2)\ge\frac{\sqrt n}{16}.
\]
As the triangle flattens, its centered inradius tends to zero while
the section stays fixed. Proposition~\ref{prop:width} also requires
control of the inradius, the smallest singular value of $X$ and, for
nonsymmetric $A$, the ordered pairings of the columns.

Let $N_i(k)$ be the number of times a vertex oracle has
returned $X_i$ in the first $k$ calls. By~\eqref{sums},
\[
 x_k=Xp_k\qquad\text{and}\qquad
 p_k=\frac1k\big(N_1(k),\ldots,N_m(k)\big)\in\Delta_{m-1}.
\]
Now $k^2\norm{p_k}^2=\sum_i N_i(k)^2$ and $\sum_i N_i(k)=k$. Thus
an upper bound on $\norm{p_k}$ yields, by Cauchy--Schwarz, a lower
bound on the number of distinct vertices returned by the oracle.

\begin{corollary}[Visits to the vertices]\label{cor:visits}
Under the assumptions of Theorem~\ref{thm:gauss}, with probability at least
$1-e^{-cd}$, every run with a vertex oracle satisfies, simultaneously for all
$k\ge1$,
\begin{equation}\label{visits}
 \sum_{i=1}^m N_i(k)^2\asymp_{\lambda,L} k+\frac{k^2}{d}
 \qquad\text{and}\qquad
 \#\{i:N_i(k)>0\}\asymp_{\lambda,L}\min\{k,d\}.
\end{equation}
On the same event, even for an oracle selecting arbitrary minimizers, every
representation $x_k=Xp$ with $p\in\Delta_{m-1}$ satisfies
$\#\operatorname{supp}p\ge c_{\lambda,L}\min\{k,d\}$.
\end{corollary}

For the first $k_d=o(d)$ calls we can say more. As we show
in Section~\ref{sec:early}, we have, in probability, uniformly over
$1\le k\le k_d$ and all runs with a vertex oracle,
\[
 k\norm{x_k}^2=1+o(1),\qquad
 k\ip{Sx_k}{x_k}=\frac{\operatorname{tr} S}{d}+o(1),\qquad
 \sum_{i=1}^m N_i(k)^2=k+o(k).
\]
In particular, the number of repeated visits is $o(k)$, since it is
at most $\sum_{i=1}^m\binom{N_i(k)}2$. For symmetric $A$ the second
relation gives $f(x_k)=(1+o(1))\operatorname{tr}(A)/(2dk)$.

So far we have been interested in the answers to the \emph{first}
$k$ calls to the LMO. A natural question is whether the same
behavior persists throughout the entire trajectory of the algorithm.
To this end, consider an arbitrary window of $k$ consecutive calls
starting at time $t$ and put
\[
 N_i(t,k):=N_i(t+k)-N_i(t)\qquad\text{and}\qquad
 V(t,k):=\#\{i:N_i(t,k)>0\},
\]
so that $N_i(t,k)$ counts the number of visits to $X_i$ and
$V(t,k)$ denotes the number of distinct vertices among
$v_t,\ldots,v_{t+k-1}$.

Our next result shows that, with probability exponentially close
to one in $d$, the estimates in~\eqref{visits} hold simultaneously
for every such window and every choice of a vertex oracle,
irrespective of how long the algorithm has been running.
More precisely, the number of distinct vertices visited in any
window of length $k$ is of order $k$ for $k\leq d$ and of order
$d$ for $k\geq d$. Moreover, the sum of the squared visit counts
is, up to a constant factor, as small as possible for any sequence
of $k$ choices among $m$ points.

\begin{mainthm}[Visits in every window]\label{thm:windows}
Under the assumptions of Theorem~\ref{thm:gauss}, with probability at
least $1-e^{-cd}$, every run with a vertex oracle satisfies,
simultaneously for all integers $t\ge0$ and $k\ge1$,
\begin{equation}\label{visits-windows}
 \sum_{i=1}^m N_i(t,k)^2\asymp_{\lambda,L} k+\frac{k^2}d\qquad\text{and}\qquad
 V(t,k)\asymp_{\lambda,L}\min\{k,d\}.
\end{equation}
\end{mainthm}

Taking $t=0$ recovers~\eqref{visits}. For $t>0$ the linear form at the
beginning of the window need no longer vanish. We can bound the norm of the
sum of the answers by $\norm{z_{t+k}-z_t}\le2\kap(K,A)$, but applying
\eqref{fiber} together with~\eqref{random-width} and~\eqref{good-geometry}
to $b=(N_i(t,k))_{i=1}^m$ then gives only $O_{\lambda,L}(d+k^2/d)$ for
the sum of squares. The improvement to $O_{\lambda,L}(k)$ for $k\le d$
is sharp, since integrality and Cauchy--Schwarz give
$\sum_i N_i(t,k)^2\ge\max\{k,k^2/m\}$.
The distance and visit estimates extend to radial projections
onto the boundaries of convex bodies $D$ satisfying
$r_0\B_2^d\subseteq D\subseteq R_0\B_2^d$ for fixed
$0<r_0\le R_0$, and to uniform samples from the Euclidean
unit ball (Section~\ref{sec:radial}).

\subsection{Outline of the analysis}\label{sec:intro-analysis}
\paragraph{Arbitrary centers.}
The argument underlying Theorem~\ref{main} is as follows. Suppose,
for the time being, that the diameter of $K$ is at most one. To
bound $\kap(K,A)$ it suffices
to control two quantities associated with $F_*$  (see Proposition~\ref{det}). The first is the
\emph{score gap}, i.e., the minimum of $\ip{Ax^*}{X_i-x^*}$ over
$X_i\notin F_*$, the minimum over the empty set being $+\infty$.
Indeed, once $\norm{x_k-x^*}$ is less than this gap divided by $L$,
every $X_i$ outside $F_*$ has a strictly larger value of the linear
form given by $Ax_k$ than $x^*$, and the LMO necessarily returns a
point of $F_*$. From this time on, provided the same estimate holds
at all subsequent steps, we are adding vectors $v_k-x^*$ parallel
to $F_*$. To bound the sums of these vectors we use the second
quantity, the \emph{relative inradius at $x^*$}, i.e., the supremum
of the radii of balls centered at $x^*$ in the affine hull of $F_*$
and contained in $F_*$.

In order to get the required preliminary estimate on the distance,
we compare the value of the linear form at the point returned by the
LMO with the values at this same point of the linear forms used at
earlier iterations. The comparison gives an inequality for the inner products
$\ip{Au_j}{u_i}$ of the increments $u_i=v_i-x^*$, $j<i$, in which
we may assign any decreasing nonnegative weights to the pairs
according to their distance $i-j$. In Lemma~\ref{lem:displacement}
we choose the weights as the Taylor coefficients of a function on
the unit disk. The bound on the angle between $x$ and $Ax$
following~\eqref{op} determines the exponent $\rho(L)$ in the
resulting estimate $O_L(k^{-\rho(L)})$ for the norm of the
average increment.
We use this estimate twice. Applied to the first $k$ answers of the
LMO, it tells us how many calls suffice to ensure that all subsequent
answers belong to $F_*$. Applied to a suitable block of these latter
answers, it allows us to bound the component of $k(x_k-x^*)$ parallel
to $F_*$.

The difficulty with estimating the two geometric quantities is that
the linear form exposing $F_*$ depends on the very points at which
it has to be evaluated. To get around this difficulty, delete $X_i$
and denote by $\tilde x_i$ the solution to the VI on the convex
hull of the remaining points. Conditional on the latter, the quantity
\[
 \ip{A\tilde x_i}{X_i-\tilde x_i}
 =\ip{A\tilde x_i}{\bar X_i-\tilde x_i}
   +\frac{\sigma}{\sqrt d}\ip{A\tilde x_i}{g_i}
\]
is Gaussian. Now, when $X_i\notin F_*$, deleting $X_i$ leaves $x^*$
feasible, whence $\tilde x_i=x^*$. We can thus bound the probability
of a small score gap. When $X_i$ is a vertex of a proper solution
face of positive dimension, strong monotonicity allows us to relate
the change in the solution to the distance of $x^*$ from the opposite
facet of this face. A separate estimate, utilizing the common Gaussian
translation of the sample, controls the distance from zero to the
boundary of $K$.

\paragraph{Centered Gaussian points.}
To explain how the upper bound of order $\sqrt d$ for the FW
constant in Theorem~\ref{thm:gauss} arises, suppose that $K$
contains a Euclidean ball of radius $r_{\mathrm{in}}>0$ centered at the
origin and is contained in a concentric Euclidean ball of
radius $R$, i.e.,
\[
 r_{\mathrm{in}}\B_2^d\subseteq K\subseteq R\B_2^d.
\]
For $A=\id_d$, the algorithm~\eqref{fw} is closely related to
a procedure known in machine learning as \emph{herding}.
The idea of herding is to approximate a prescribed mean vector
by the arithmetic mean of a sequence of greedily selected points.
As shown by \citet[Section~4]{BLO}, its Frank--Wolfe formulation
with target mean zero coincides with~\eqref{fw} for $A=\id_d$.
The convergence estimate of \citet[Proposition~1]{CWS},
in the form given by \citet[Section~4.2]{BLO}, yields
\[
 \norm{x_k}\leq\frac{2\operatorname{diam}(K)^2}{r_{\mathrm{in}} k}.
\]
In the Gaussian case, with high probability $R$ is bounded and we can take $r_{\mathrm{in}}$
of order $1/\sqrt d$. For symmetric $A$, the substitution $y=A^{1/2}x$
reduces~\eqref{fw} to the case of the identity on $A^{1/2}K$. The inner
ball is still contained in the transformed domain and its diameter
is at most $\sqrt L$ times that of $K$.

To see what happens in the general case, put $J=(A-A^\top)/2$, so
that $A=S+J$. For the states in~\eqref{sums} we have
\begin{equation}\label{obstruction}
 \frac{\ip{Sz_{k+1}}{z_{k+1}}-\ip{Sz_k}{z_k}}2
 =\ip{Az_k}{v_k}-\ip{Jz_k}{v_k}+\frac12\ip{Sv_k}{v_k}.
\end{equation}
By comparison with the minimum over the inner ball, the first term
on the right is at most $-r_{\mathrm{in}}\norm{Az_k}\le-r_{\mathrm{in}}\norm{z_k}$, and the
last one is at most $LR^2/2$. Were $J=0$, this would imply decrease
of the quadratic form for $\norm{z_k}>LR^2/(2r_{\mathrm{in}})$. The middle
term, however, can be of either sign and of order $\norm{z_k}$,
while $r_{\mathrm{in}}$ is of order $1/\sqrt d$.

We therefore consider the contribution of $J$ over $n$ consecutive
steps. Setting $D:=\sum_{i=t}^{t+n-1}v_i$ and substituting
$z_i=z_t+\sum_{j=t}^{i-1}v_j$, we get
\[
 \sum_{i=t}^{t+n-1}\ip{Jz_i}{v_i}
 =\ip{Jz_t}D+\sum_{t\le j<i<t+n}\ip{Jv_j}{v_i}.
\]
Observe that reversing the order of the $n$ answers preserves $D$
and changes the sign of the double sum. We need an estimate valid
for all orderings the LMO can produce. Specifically, for fixed
$r,R,L,H$ we obtain in Proposition~\ref{prop:geometric}
a cycling bound of order $\sqrt q$ provided that $K$ contains the
ball of radius $r/\sqrt q$ about zero and for every list of $n$
points in $K$ we have
\[
 \left|\sum_{t\le j<i<t+n}\ip{Jv_j}{v_i}\right|
 \le \frac{\norm{D}^2}{4}+\frac{Hn^2}{q}.
\]
It suffices to control the average of the squared displacements
for one suitably chosen block length. To find it we compare
the average increments on the two halves of an interval and sum the
resulting inequalities over successive doublings of its length.
For a Gaussian sample we take $q=w(X)^{-2}$. The estimate on the
section radius allows us to control the coefficients of a block of
increments in terms of its displacement. By introducing a random
ordering of the distinct indices we account for repeated visits.
What remains is to estimate the strictly upper triangular parts of
the matrices of pairings $\ip{JX_i}{X_j}$ on small subsets of columns,
uniformly in their orderings. Successive bisection of the ordered
subsets reduces the probabilistic part of the argument to estimates
for pairs of disjoint subsets.

For Theorem~\ref{thm:windows} we use the same triangular estimate with
$A$ in place of $J$. Each previous visit to $X_i$ contributes the
positive quantity $\ip{AX_i}{X_i}$ to the current value $\ip{Az_n}{X_i}$.
To bound the total contribution of such repetitions in a window, we
compare with the vertices visited in a longer window immediately
preceding it. Starting each comparison at the last visit to the
corresponding vertex counts its diagonal contribution just once up to
the beginning of the new window. A random ordering of the indices
allows us to control the remaining terms despite the different starting
times of these comparisons.

\subsection{Two applications}\label{sec:intro-apps}

We mention two consequences of Theorems~\ref{thm:gauss} and~\ref{thm:windows},
discussed in Section~\ref{sec:apps}. The first deals with the point
$Xp_k$ produced by the algorithm and the second with the vector of
coefficients $p_k$ itself.

\paragraph{Approximation by averages.}
Suppose we want to approximate zero by the arithmetic mean of $k$ of
the given points, repetitions being allowed. In principle, for every
$k$ we could solve a separate discrete optimization problem. It turns
out that in the centered Gaussian case a single run of~\eqref{fw}
with a vertex oracle solves all these problems for $1\le k\le d$
within a constant factor. Specifically, with high probability we
have (see Corollary~\ref{cor:approx}), simultaneously
for all such runs,
\[
  \norm{x_k}\asymp_{\lambda,L}
  \min_{i_1,\ldots,i_k\in\{1,\ldots,m\}}
  \left\|\frac1k\sum_{j=1}^k X_{i_j}\right\|_2
  \qquad(1\le k\le d).
\]
In fact, the same conclusion holds for the mean of \emph{any} $k$
consecutive answers of that run.

\paragraph{Best responses.}
The sequence of points returned by a vertex oracle admits a
natural interpretation in terms of a population game.
Consider a population in which each individual chooses one of
$m$ alternatives, called pure strategies, and associate with
each strategy $i\in\{1,\ldots,m\}$ the point $X_i$. A population state
$p=(p_1,\ldots,p_m)\in\Delta_{m-1}$ describes the distribution
of strategies within the population, with $p_i$ representing
the proportion of individuals choosing strategy $i$. We call the
corresponding weighted average
\[
  x=Xp=\sum_{i=1}^m p_iX_i\in K
\]
the aggregate of the population at state $p$.

Suppose that the cost of playing strategy $i$ against strategy
$j$ is given by $c_{ij}=\ip{AX_j}{X_i}$. Note that $c_{ij}$
and $c_{ji}$ need not coincide. The expected cost of playing
strategy $i$ against a randomly chosen member of the population
is therefore
\[
  c_i(p)=\sum_{j=1}^m p_jc_{ij}.
\]
A strategy minimizing this cost is called a pure best response
to $p$. A population state $p$ is an equilibrium if every
strategy $i$ with $p_i>0$ is a best response to $p$.

Now suppose that the first $k$ calls to the vertex oracle
return $v_\ell=X_{i_\ell}$, $0\le\ell<k$. Then $p_k$ records
the relative frequencies with which the individual strategies
have been chosen. Consequently, the cost of strategy $i$
against the empirical distribution $p_k$ is
\[
 c_i(p_k)
 =\frac1k\sum_{\ell=0}^{k-1} c_{i,i_\ell}
 =\Big\langle A\Big(\frac1k\sum_{\ell=0}^{k-1}X_{i_\ell}\Big),
 X_i\Big\rangle
 =\ip{Ax_k}{X_i}.
\]
Thus, selecting a minimizing $X_i$ in the next call to the LMO
is equivalent to choosing a pure best response to the empirical
distribution of all previous choices.

Theorem~\ref{thm:gauss} bounds the Euclidean norm of the
aggregate $x_k=Xp_k$.
Since the same aggregate can be obtained
from different distributions, a bound on this norm does not by itself
give a bound on the distance of $p_k$ to a particular equilibrium.
We show in Corollary~\ref{cor:game} that, with high
probability, the distance of $p_k$ to the \emph{set} of equilibria is
of the same order as $\norm{Xp_k}$. The estimates of
Theorem~\ref{thm:gauss} thus apply to the empirical distribution of
best responses as well. Using Theorem~\ref{thm:windows}, we obtain
the same bounds for the empirical distribution in every window of
$k$ consecutive responses.

\subsection{Related work}\label{sec:related}

\paragraph{Variational inequalities.}
\begingroup
For strongly monotone $C^1$ operators on compact convex sets,
\citet[Theorem~10]{Hough} proves that $x_k\to x^*$. For cocoercive
operators on strongly convex sets, he obtains an $O(1/k)$ bound on
the FW gap for the step sizes in~\eqref{fw}
\citep[Theorem~14]{Hough}. In posing the question of rates on sets
that are not uniformly smooth, \citet[p.~20]{Hough} singles out
polytopes.

On every compact convex set, \citet[Lemma~2 and the subsequent gap estimate]{HarksFWrev} bounds the FW
gap for monotone Lipschitz operators by
$O((\log\log k/\log k)^{1/3})$. Under the normalization in~\eqref{op},
strong monotonicity and the VI give
\[
 \norm{x_k-x^*}^2\le \ip{F(x_k)}{x_k-x^*}
 \le \max_{v\in K}\ip{F(x_k)}{x_k-v}.
\]
Thus the general gap estimate yields a distance bound of order
$(\log\log k/\log k)^{1/6}$. If $K$ is a polytope or $x^*$ lies
in the relative interior of $K$, \citet[Theorems~1 and~5]{HarksFWrev}
gives the sharper distance bound $O(1/k)$.

If the only information on the compact convex set $K$ is
its diameter $D$, the best uniform rate is quite different.
In a companion paper \citep{HPUniform} we show that for
$1$-strongly monotone, $L$-Lipschitz operators the worst-case
distance after $k$ calls of~\eqref{fw}, over all dimensions, is of
order $Dk^{-\rho(L)}$. This holds without any differentiability
assumption. Here we ask how the constant in the $1/k$ estimate
depends on the geometry of a given polytope. In Section~\ref{sec:comparison}
we adapt the Fourier argument for affine operators from that paper
to a block of consecutive answers starting at an intermediate iterate.
\par\endgroup

For a finite set of increments containing zero in its convex hull,
\citet[Theorem~1 and Corollary~1]{HarksPoly} uses an invariant
polytope to bound the states of the greedy recursion. For an affine
strongly monotone operator and a vertex oracle,
\citet[Corollary~4]{HarksPoly} applies this bound when $F(x^*)$ is
orthogonal to the space parallel to the polytope, in particular
when $x^*$ belongs to its relative interior. By first identifying
the solution face and then applying the cycling bound in the space
parallel to this face, \citet[Corollary~2]{HarksFWrev} also treats
boundary solutions under the corresponding coercivity assumption
on the face.

More generally, \citet[Theorems~1 and~3]{HarksFWrev} considers
monotone Lipschitz operators differentiable at a solution, with the
derivative coercive in directions parallel to the exposed face.
Theorem~1 in that paper gives the last-iterate estimate for arbitrary
exact minimizers, and Theorem~3 accounts also for additive errors of
the LMO. In our terminology, the former result ensures the finiteness
of $\kap(K,A)$. For the dependence of the constant on the time needed to identify
the solution face and on the cycling bound, see
\citet[Sections~4.3 and~5.3]{HarksFWrev}.

\begingroup
\paragraph{Minimum-norm points.}
For $A=\id_d$, the VI asks for the point of $K$ closest to zero.
\citet*[Theorem~2.2]{DLHR} reduce linear programming in strongly
polynomial time to computing the squared distance from zero to a
simplex given by its vertices. Their exponential lower bound for
Wolfe's method \citep[Theorem~1.7]{DLHR} concerns the rule that inserts
an improving point of least norm. In~\eqref{fw} we minimize
$\ip{x_k}x$ over $K$ and average the successive answers.
\par\endgroup

\paragraph{Convex minimization.}
For $A=A^\top$ and $0\in K$ the inequalities
$\norm x^2/2\le f(x)-f(0)\le L\norm x^2/2$ convert~\eqref{rate} into
an $O_{\lambda,L}(\min\{1/k,d/k^2\})$ bound on the inaccuracy in the
objective. For every run with a vertex oracle the best constant in
the $1/k^2$ bound is, with high probability, of order $d$.

Recall that in our application to best responses in
Section~\ref{sec:game} each of the $k$ answers should enter the
approximate solution with weight $1/k$. In convex minimization one
has considerable freedom in choosing the weights. For smooth convex
objectives with a unique minimizer in the relative interior and a
H\"older error bound of exponent $1/2$, \citet[Theorem~3.6]{WKP} obtain $O(1/k^2)$ inaccuracy in the
objective with step sizes $4/(k+4)$. \citet[Theorem~3.2 of the preprint]{WPP} establish linear convergence on
polytopes for line search and short steps under a curvature bound and
a radial error bound of exponent $1/2$.

For the quadratic objective in question and $0\in\operatorname{int}K$,
an inner ball implies local dual sharpness of order $q=2$ for every
fixed rule of the LMO, and strong convexity implies a local H\"older
error bound of order $r=2$. By
\citet[Definitions~3.1 and~4.1, Theorem~4.2]{PokBeyond} one
gets in this case an $O(1/k^2)$ objective bound for exact line search,
short steps and the step sizes $2/(k+2)$. When arbitrary linear queries
are allowed, \citet[Theorems~3.1 and~3.2]{PokOptimal} obtains,
for smooth strongly convex objectives on $\alpha$-strongly convex
sets of diameter $D$, matching upper and worst-case expected lower
bounds of order $T^{-4}$ for $T$ calls and fixed parameters with
$0<\alpha D<2$. In~\eqref{fw} the query directions are prescribed
and the domain is a polytope even when all $X_i$ belong to the unit
sphere (Theorem~\ref{thm:radial}).

\paragraph{Conditioning and sparse approximation.}
For a simplex subject to Gaussian perturbations \citet[Theorem~1.2 and Section~3.3]{RS} bound from below, by an
inverse polynomial, the ratio of pyramidal width to diameter. This
ratio enters the linear convergence rate in objective value of, e.g.,
away-step FW for smooth strongly convex objectives. The
\hyperlink{rem:conditioning}{remark following Theorem~\ref*{main}}
shows that an exponentially small vertex--facet distance is compatible
with a Frank--Wolfe constant of order $\sqrt d$.

\citet[Definition~3, Theorem~2 and Proposition~5]{Vij}
uses metric entropy to bound from below the number of vertices needed
for sparse approximation on spherical and Gaussian random polytopes.
The bounds are for the worst choice of a target given the polytope.
For the convex hull of $m$ independent standard Gaussian vectors,
Proposition~5 of \citet{Vij} assumes
$d\ge6$ and $10d\log^2 d\le m\le\alpha d^\alpha$ for some
fixed $\alpha>0$.
In Theorem~\ref{thm:gauss} we have $\lceil\lambda d\rceil$ points
and $A$ is fixed prior to sampling. With high probability the target
is zero. For this target the lower bound holds for every vertex oracle
and matches the upper bound up to time $d$. The upper bound applies
to all minimizers and all $k\ge1$.

\paragraph{Random sections and convex hulls.}
In the language of optimal recovery, the section by the kernel of a
linear information mapping consists of the inputs indistinguishable
from zero. \citet{HKNPU} compare the radii of random sections of
ellipsoids with the smallest possible radii at the same codimension.
This comparison was extended to $\ell_p$-ellipsoids by \citet{HPS}
(see also \citet{GLTV}). In our setting, the matrix $X$
induces the linear information mapping $p\mapsto Xp$. Two probability
vectors $p,q\in\Delta_{m-1}$ are therefore indistinguishable if and
only if $p-q\in\ker X$. The estimate~\eqref{fiber} also allows us to
compare probability vectors whose images under $X$ are close but
need not coincide.

While the crosspolytope $\B_1^m$ enters our analysis
through its section by $\ker X$, it is interesting to observe
what happens when we consider its image under $X$.
Replacing $K=X\Delta_{m-1}$ by its symmetrization
\[
 K_{\mathrm{sym}}:=X\B_1^m=\conv\{\pm X_1,\ldots,\pm X_m\}
\]
leaves $w(X)$ unchanged but fundamentally alters the behavior
of the FW iterates. Indeed, choose a vertex $v$ of
$K_{\mathrm{sym}}$ of maximal Euclidean norm.
For $A=\id_d$ and $x_0=0$, a vertex oracle may alternate
between $v$ and $-v$, since
$\ip{v}{u}\geq-\norm{v}^2$ for every $u\in K_{\mathrm{sym}}$.
Consequently,
\[
 x_{2k}=0,\qquad x_{2k+1}=\frac{v}{2k+1}
 \qquad(k\geq0),
\]
and hence $\kappa(\mathbf x)=\norm{v}$.
In particular, the lower bounds for vertex oracles in
Theorem~\ref{thm:gauss} no longer hold in general.

\section{Gaussian perturbations of arbitrary points}\label{sec:smooth}
Let us return to the example of Section~\ref{sec:questions}.
Recall that, for an integer $n\ge4$, we set $h=1/(8\sqrt n)$
and considered the triangle
\[
  K_n=\conv\{(-1/2,h),(1/2,h),(1/4,-h)\}
\]
together with $A=\id_2$ and the starting point $x_0=(0,h)$
(see Figure~\ref{fig:triangle-example} for the case $n=4$).
The horizontal side of $K_n$ has length one and is the longest
of the three sides. The other two sides intersect the horizontal
axis at $(-1/8,0)$ and $(3/8,0)$, respectively. Hence the origin
lies in the interior of $K_n$ and $x^*=0$. The triangle has only three vertices. What, then, prevents the
arithmetic means of the vertices selected by the LMO from
approaching the origin at a $1/k$ rate with a constant independent
of $n$? At the starting point $x_0=(0,h)$, the LMO minimizes the linear
form $y=(y_1,y_2)\mapsto\ip{x_0}{y}=hy_2$ over $K_n$.
Its unique minimizer is the lower vertex $v_0=(1/4,-h)$.
Since $\gamma_0=1$, we obtain $x_1=v_0$.
We claim that
\[
 z_k=kx_k=\big((-1)^{k-1}/4,(k-2)h\big)\qquad(1\le k\le n).
\]
Indeed, suppose the formula holds for $k<n$. Of the two upper vertices, the
better one for the linear form $\ip{z_k}{\cdot}$ has value $-1/8+(k-2)h^2$. The
value at the lower vertex is at least $-1/16-(k-2)h^2$. Since $2(k-2)h^2<1/16$,
the LMO has a unique answer, namely $v_k=((-1)^k/2,h)$. This proves the claim.
Thus, having chosen the lower vertex once, the oracle alternates between the
upper vertices for $n-1$ calls. The absolute value of the horizontal component of
the average decreases, while its vertical component approaches $h$. For $1\le
k\le3$ the first component has absolute value $1/(4k)>h/2$. For $4\le k\le n$ the
second is $(1-2/k)h\ge h/2$ and the first is nonzero. We get $\norm{x_k}>h/2$ for
all $k\le n$ and, in particular,
\[
 \kap(K_n,\id_2)\ge\norm{z_n}\ge(n-2)h\ge\sqrt n/16 .
\]

\subsection{What information on the domain is needed?}

In the example just considered, the ball about the solution contained in $K_n$
has radius at most $h$. How should one modify this parameter when the solution is
on the boundary of $K$? Observe that at $x^*$ the LMO can return any point of
$F_*$. It is thus natural to measure the radius of a ball \emph{in this face}. In
addition, we need to know how much we can perturb the argument $Ax^*$ of the
oracle and still be sure that its answer belongs to $F_*$. This latter question
is settled by the gap between the minimum of the linear form and its values at
the generating points outside $F_*$.

\begin{prop}[The solution face]\label{det}
Let $K=\conv\{Y_1,\ldots,Y_m\}$ have diameter at most one, $A$ satisfy \eqref{op}
and $x^*$ solve \eqref{vi}. Write $F_*=\argmin_{y\in K}\ip{Ax^*}y$ and
$T=\operatorname{span}(F_*-F_*)$. Suppose the score gap and the relative inradius
at $x^*$ are both at least $\eta$ for some $0<\eta\le1$, i.e.,
\begin{equation}\label{geom}
 \ip{Ax^*}{Y_i-x^*}\ge\eta\quad(Y_i\notin F_*),
 \qquad x^*+\eta(\B_2^d\cap T)\subseteq F_* .
\end{equation}
Then $\kap(K,A)\le(16L^2/\eta)^{q_L+1}$, where
$q_L=\pi/\arcsin(1/L)$. If $A$ is symmetric,
$\kap(K,A)\le8L^{7/2}/\eta$.
\end{prop}

For $0\in K$ the first requirement in~\eqref{geom} is vacuous, since $F_*=K$. At
the other extreme, when $F_*=\{x^*\}$, the second requirement is vacuous.

To see how the two requirements enter the argument, suppose we already have an
estimate on $\norm{x_k-x^*}$ tending to zero, possibly very slowly. By the first
relation in~\eqref{geom}, from some time $M$ on, all the answers $v_k$ of the LMO
belong to $F_*$. This need not be so for \emph{any} of the iterates $x_k$, since
the first $M$ answers enter every subsequent average. However, the component of
$k(x_k-x^*)$ orthogonal to $T$ no longer changes. It remains to bound the
component parallel to $T$. Here the second relation in~\eqref{geom} comes into
play.

In fact, one estimate on averages of consecutive increments will serve both
purposes. We derive it next, prove Proposition~\ref{det} in
Section~\ref{sec:proof-face} and verify~\eqref{geom} for the rescaled random
polytope in Section~\ref{sec:proof-smoothed}.

\subsection{Comparing the values of successive linear forms}\label{sec:comparison}

What changes in the linear form presented to the LMO from one call
to the next? Multiplying its defining vector $Ax_i$ by $i$ and
using~\eqref{fw}, we get
\[
 (i+1)Ax_{i+1}-iAx_i=Av_i=A(v_i-x^*)+Ax^*.
\]
The last term has nonnegative inner product with every point of
$K-x^*$ by~\eqref{vi}. On passing to the space parallel to $F_*$
its projection vanishes. The following setting covers both situations.

Let $A\in\R^{d\times d}$ satisfy~\eqref{op} and let
$U\subseteq\R^d$ be a compact convex set containing the origin.
Further, let $g\in\R^d$ satisfy $\ip gu\ge0$ for all $u\in U$.
Given $p_0\in\R^d$ and an integer $N\ge1$, consider,
for $0\le i<N$, the recursion
\begin{equation}\label{score-block}
 u_i\in\argmin_{u\in U}\ip{p_i}u,\qquad
 h_i=-\ip{p_i}{u_i},\qquad p_{i+1}=p_i+Au_i+g .
\end{equation}

Observe that the answer $u_i$ of the LMO at time $i$ was also available
at every earlier time $j$. Comparing the values of the two linear forms
at this same point, we first estimate the contribution of all pairs of
increments at most $r$ steps apart, for each $1\le r<N$. Taking
nonnegative linear combinations of these estimates then allows us to
assign decreasing weights to the pairs as their distance increases.

\begin{lemma}\label{lem:backward}
Suppose $h_i\ge h_0$ for $0\le i<N$ in \eqref{score-block}. For any $c_1\ge
c_2\ge\cdots\ge0$,
\begin{equation}\label{lag-bound}
 \sum_{0\le\ell<i<N}c_{i-\ell}\ip{Au_\ell}{u_i}\le0 .
\end{equation}
\end{lemma}
\begin{proof}
For $0\le j<i<N$ we have $\ip{p_j}{u_i}\ge\ip{p_j}{u_j}=-h_j$,
whereas $\ip{p_i}{u_i}=-h_i$. Since $\ip g{u_i}\ge0$, it follows that
\begin{equation}\label{block-score}
 \sum_{\ell=j}^{i-1}\ip{Au_\ell}{u_i}
 \le \ip{p_i-p_j}{u_i}\le h_j-h_i .
\end{equation}
Let $1\le r<N$. On setting $j=\max\{0,i-r\}$ and summing over $i=1,\ldots,N-1$,
we count on the left precisely the pairs at distance at most $r$, each once. On
the right the terms involving the $h_i$ reduce to
$rh_0-\sum_{i=N-r}^{N-1}h_i\le0$. This proves~\eqref{lag-bound} for $c_a=\mathbf
1_{\{a\le r\}}$. For general weights and $N\ge2$, we may set
$c_N=0$, since this coefficient does not enter the sum. Multiplying the inequality for each
$r$ by $c_r-c_{r+1}\ge0$ and summing over $1\le r<N$ gives every pair
at distance $a$ the weight $\sum_{r=a}^{N-1}(c_r-c_{r+1})=c_a$.
For $N=1$ the sum in~\eqref{lag-bound} is empty.
\end{proof}

For symmetric $A$ we can take all the weights equal to one and
complete the square. For general $A$, which weights should we use?
Let us write the increments as the coefficients of a polynomial
$V$. We want to estimate its value at one. Multiplying $V^*AV$
by a power series with decreasing nonnegative coefficients and
integrating over the unit circle gives precisely the weighted sum
in~\eqref{lag-bound}, up to the diagonal terms. We shall choose
the power series so as to give particular weight to a neighborhood
of one.

\begin{lemma}\label{lem:displacement}
Under the assumptions of Lemma~\ref{lem:backward} we have
\[
 \left\|\frac1N\sum_{j=0}^{N-1}u_j\right\|_2
 \le 3\sqrt L\,N^{-\rho(L)}
 \left(\frac1N\sum_{j=0}^{N-1}\norm{u_j}^2\right)^{1/2},
 \qquad \rho(L)=\frac{\arcsin(1/L)}{\pi}.
\]
\end{lemma}
\begin{proof}
We may assume $N\ge2$, since for $N=1$ the assertion is immediate.
Put $\psi=\arcsin(1/L)$, $a=2\psi/\pi$ and
$r=1-1/N$. For $z\in\mathbb C$ with $|z|\le1$, let
\[
 V(z)=\sum_{j=0}^{N-1}u_j z^j,\qquad w=1-rz,\qquad
 f(z)=w^{-a}=\sum_{j\ge0}c_j z^j .
\]
Since $\operatorname{Re}w\ge1-r=1/N>0$, we may use the
principal branch of the complex logarithm to define
$w^{-a}=\exp(-a\log w)$. In particular, $f(0)=1$.
By the generalized binomial theorem, we have $c_0=1$ and
\[
 c_j=\frac{a(a+1)\cdots(a+j-1)}{j!}r^j,
 \qquad j\ge1.
\]
Consequently, since $0<a\le1$ and $0<r<1$, we obtain
\[
 \frac{c_{j+1}}{c_j}=r\frac{j+a}{j+1}\le1,
 \qquad j\ge0.
\]
Here and in the remainder of the proof, $\int$ denotes integration
over the unit circle with respect to normalized arc length,
and $V(z)^*$ denotes the conjugate transpose of $V(z)$.
Expanding the product, we obtain
\[
 f(z)V(z)^*AV(z)
 =\sum_{\ell\ge0}\sum_{i,j=0}^{N-1}
 c_\ell z^{\ell+j}\overline{z}^{\,i}\ip{Au_j}{u_i}.
\]
By orthogonality, only those terms for which $\ell+j=i$
contribute to the integral. Recalling that $c_0=1$, we thus
obtain
\begin{align*}
 \int\operatorname{Re}(f V^* A V)
 &=\sum_{j=0}^{N-1}\ip{Au_j}{u_j}
  +\sum_{0\le j<i<N}c_{i-j}\ip{Au_j}{u_i}\\
 &\le L\sum_{j=0}^{N-1}\norm{u_j}^2,
\end{align*}
where the last inequality follows from
Lemma~\ref{lem:backward} and the assumption $\op A\le L$.

To see the reason for the choice of $a$, observe that for
$v\in\mathbb C^d$ we have $\operatorname{Re}(v^*Av)=v^*Sv\ge\norm v^2$
and $|v^*Av|\le L\norm v^2$. Thus
$|\operatorname{Im}(v^*Av)|\le\sqrt{L^2-1}\,\norm v^2
=\cot(\psi)\norm v^2$. Writing $\theta=|\arg w|<\pi/2$ we get
\[
 \operatorname{Re}(f v^* A v)
 \ge |w|^{-a}\frac{\sin(\psi-a\theta)}{\sin\psi}\norm v^2
 \ge \frac{2}{\pi N}|w|^{-1-a}\norm v^2 .
\]
Indeed, since $0<\psi\le\pi/2$, $0\le\theta<\pi/2$ and
$a=2\psi/\pi$, the concavity of the sine function on
$[0,\pi/2]$ yields
\[
 \sin(\psi-a\theta)
 =\sin\left(\left(1-\frac{2\theta}{\pi}\right)\psi\right)
 \ge \left(1-\frac{2\theta}{\pi}\right)\sin\psi.
\]
Moreover, using $\sin t\le t$ for $t\ge0$, we obtain
\[
 \frac{\pi}{2}-\theta
 \ge\cos\theta
 =\frac{\operatorname{Re}w}{|w|}
 \ge\frac{1}{N|w|}.
\]

It remains to recover $V(1)$. For this purpose, let
\[
 \Phi(z):=\sum_{j\in\mathbb Z}r^{\dist(j,[0,N-1])}z^j,
 \qquad z\in\mathbb C,\quad |z|=1.
\]
The coefficients with indices $0,\ldots,N-1$ all equal one, so
$V(1)=\int\overline\Phi V$. By Parseval's identity,
\[
 \int|\Phi|^2=N+\frac{2r^2}{1-r^2}\le2N,\qquad
 \int|w\Phi|^2=1-r^2+(N-1)(1-r)^2\le3/N.
\]
For the second identity, multiplication by $1-rz$ leaves coefficients
$(1-r^2)r^{-j}$ for $j\le0$, $1-r$ for $1\le j<N$ and zero otherwise.
By H\"older's inequality, with weight $(1+a)/2$ on the second integral,
$\int |w|^{1+a}|\Phi|^2\le3N^{-a}$. For $a=1$ this is just the
second estimate. Cauchy--Schwarz now gives
\[
 \norm{V(1)}^2
 \le \left(\int|w|^{1+a}|\Phi|^2\right)
     \left(\int|w|^{-1-a}\norm V^2\right)
 \le \frac{3\pi}{2}L N^{1-a}\sum_{j=0}^{N-1}\norm{u_j}^2 .
\]
Dividing by $N^2$ proves the assertion.
\end{proof}

\subsection{Proof of Proposition~\ref{det}}\label{sec:proof-face}

Let us return to the polytope in Proposition~\ref{det}. How close
to $x^*$ do we have to be in order to ensure that the LMO returns a
point of $F_*$? Recall that the gap in~\eqref{geom} is at least $\eta$
and that the diameter of $K$ is at most one. Thus it suffices to
change the vector $Ax^*$ defining the linear form by at most $\eta/2$.
We first use Lemma~\ref{lem:displacement} to estimate the number of
calls after which $\norm{Ax_k-Ax^*}\le\eta/2$ continues to hold.

\begin{proof}
Put $W=16L^2/\eta$, $u_i=v_i-x^*$ and, in this proof,
$z_k=k(x_k-x^*)=\sum_{i=0}^{k-1}u_i$.

\smallskip\noindent\emph{Identification of the face.}
In~\eqref{score-block} take $U=K-x^*$, $p_i=iAx_i$ and $g=Ax^*$.
Indeed, by~\eqref{fw}, $p_{i+1}-p_i=Au_i+g$ and $u_i$ minimizes
$\ip{p_i}u$ over $U$. For $i=0$ the linear form vanishes, so this
holds for every first answer. Further, $\ip gu\ge0$ on $U$ by~\eqref{vi}
and $0\in U\subseteq\B_2^d$ by the diameter assumption. In particular,
$h_i\ge0=h_0$. Applying Lemma~\ref{lem:displacement} to the first
$k$ answers gives
\[
 \norm{x_k-x^*}
 =\left\|\frac1k\sum_{i=0}^{k-1}u_i\right\|_2
 \le 3\sqrt L\, k^{-\rho(L)}
 \le\frac{3\sqrt L}{W}\le\frac{\eta}{2L}
 \qquad(k\ge M:=\lceil W^{q_L}\rceil).
\]
Now let $k\ge M$. For every $Y_i\notin F_*$, by the diameter bound and~\eqref{geom},
\[
 \ip{Ax_k}{Y_i-x^*}\ge\eta-L\norm{x_k-x^*}\ge\eta/2 .
\]
Since $x^*$ is feasible, none of these $Y_i$ can minimize the linear form. Every
answer of the LMO is a convex combination of minimizing generators, whence
$v_k\in F_*$ for $k\ge M$.

\smallskip\noindent\emph{The recursion on the face.}
Let $P_T$ be the orthogonal projection onto $T$. For $k\ge M$ we have $u_k\in T$,
so that $z_\perp:=(\id_d-P_T)z_k$ is independent of $k$. Since $P_TAx^*=0$, the linear form
to be minimized on $U=F_*-x^*$ is given, up to a positive factor, by
$p'_k=P_TAz_k=kP_TAx_k$. Put $h'_k=-\min_{u\in U}\ip{p'_k}u$.
We have $p'_{k+1}-p'_k=P_TAu_k$, and $u_k$ minimizes
the linear form $u\mapsto\ip{p'_k}{u}$ over $U$.
Thus we are
again in the situation of~\eqref{score-block}, now with $g=0$ and
operator $P_TA|_T$. The latter satisfies~\eqref{op} on $T$, since
$\ip{P_TAy}y=\ip{Ay}y$ and $\norm{P_TAy}\le\norm{Ay}$ for $y\in T$. We claim that
\begin{equation}\label{eq:tangent}
 \eta\norm{p'_k}\le h'_k\le\norm{p'_k},\qquad
 \norm{z_k}\le\norm{p'_k}+(1+L)\norm{z_\perp} .
\end{equation}
Indeed, the first two inequalities follow from $\eta(\B_2^d\cap T)\subseteq
U\subseteq\B_2^d$ and the last one from
$\norm{P_Tz_k}\le\norm{P_TA(P_Tz_k)}\le\norm{p'_k}+L\norm{z_\perp}$. This includes the case
$T=\{0\}$.

In view of~\eqref{eq:tangent}, it suffices to bound the maximum $H=h'_j$ on an
arbitrary finite interval starting at $M$. The point is that if $H$ is large,
there must be a long block of increments with a large projection on one and the
same direction. Indeed, suppose $H>2h'_M$ and $H\ge16L$. Let $a<j$ be the last
index in the interval preceding $j$ for which $h'_a\le H/2$. The minimum over $U$
is $1$-Lipschitz in the vector defining the linear form, whence
$|h'_{i+1}-h'_i|\le L$. Thus $h'_a\ge H/2-L$ and $j-a\ge H/(2L)$. For $n=\lfloor
H/(4L)\rfloor$ and $a\le i<a+n$ we have $h'_i\ge h'_a$ and
\[
 \ip{p'_a}{u_i}\le -h'_i+L(i-a)\le-H/4+L\le-H/8 .
\]
Averaging these inequalities, using $\eta\norm{p'_a}\le H/2$ and applying
Lemma~\ref{lem:displacement} with initial score $h'_a$, we arrive at
\[
 \frac\eta4\le\left\|\frac1n\sum_{i=a}^{a+n-1}u_i\right\|_2
 \le 3\sqrt L\,n^{-\rho(L)} .
\]
Since $12\sqrt L/\eta\le W$, we get $n\le W^{q_L}$ and
$H\le8Ln\le8LW^{q_L}$. The same bound holds if $H\le2h'_M$ or
$H<16L$, since $h'_M\le LM$ and $M\le2W^{q_L}$. Finally, $\norm{z_\perp}\le M$
and $\norm{z_k}\le k$ for $k\le M$. Substitution in~\eqref{eq:tangent}
yields
\[
 \sup_{k\ge1}\norm{z_k}\le (4L+8L/\eta)W^{q_L}\le W^{q_L+1}.
\]

\smallskip\noindent\emph{The symmetric case.}
Here we can use the quadratic form $V_k=\ip{Az_k}{z_k}$ directly. By the choice
of $v_k$ and~\eqref{vi}, $\ip{Az_k}{u_k}\le-k\ip{Ax^*}{u_k}\le0$, so that
$V_{k+1}\le V_k+L$. We get $\norm{z_k}\le\sqrt{Lk}$ and may therefore take
$M=\lceil4L^3/\eta^2\rceil$ in the identification argument. Up to time $M$ we
have $\norm{z_k}\le3L^2/\eta$, which also bounds $\norm{z_\perp}$. From time $M$ on,
$\ip{Az_k}{u_k}=-h'_k$ and hence
\[
 V_{k+1}-V_k\le L-2\eta\norm{p'_k}.
\]
By~\eqref{eq:tangent}, $V_k$ cannot increase when $\norm{z_k}\ge7L^3/\eta$.
Otherwise $\norm{z_{k+1}}\le8L^3/\eta$. Thus $V_k\le L(8L^3/\eta)^2$ by
induction, as required.
\end{proof}

\subsection{The distance from zero to the boundary}

We turn to the random polytope in~\eqref{noise}. The first quantity of interest
is the distance from zero to its boundary. When zero is in the interior, this is
precisely the radius we need in~\eqref{geom}. When zero is outside the polytope,
the same distance is a lower bound on the norm of every feasible point, a bound
which remains valid on deleting any one of the generators.

To estimate this distance, it suffices to consider a \emph{fixed} convex set and
a Gaussian point. Indeed, the mean of the Gaussian perturbations is independent
of their deviations from the mean. Conditioning on the latter leaves us with a
random translation of a fixed set.

We estimate the probability of hitting a boundary strip by intersecting
a parallel body with a line in a random direction. For any point in
the strip, a fixed positive fraction of the directions place it near
an endpoint of the resulting interval.

\begin{lemma}\label{strip}
Let $C\subseteq \R^d$ be a fixed convex body and let $Z\in\R^d$ have law
$N(0,\tau^2\id_d)$ with $\tau>0$. Then, for $a>0$,
\[
 \Prob\{\dist(Z,\partial C)\le a\}\le 18\sqrt d\,a/\tau .
\]
\end{lemma}
\begin{proof}
Let $U\in\R^d$ be chosen uniformly at random on the Euclidean unit sphere and independent of $Z$.
For any unit vector $n\in\R^d$ we have
$\E\ip nU^2=1/d$ and $\E\ip nU^4=3/(d(d+2))$ by rotation invariance.
The Paley--Zygmund inequality applied to $\ip nU^2$ yields
\[
 \Prob\{|\ip nU|\ge 1/(2\sqrt d)\}
 \ge \left(1-\frac14\right)^2
      \frac{(\E\ip nU^2)^2}{\E\ip nU^4}\ge\frac3{16}.
\]

Fix $z$ with $\dist(z,\partial C)\le a$. Take $y\in\partial C$ with
$\norm{z-y}\le a$ and an outer unit normal $n$ at $y$.
Then $z$ belongs to $C+a\B_2^d$, which is contained in the
halfspace
\[
  \big\{x\in\R^d:\ip{n}{x-y}\leq a\big\}.
\]
If $|\ip nU|\ge 1/(2\sqrt d)$, the distance from $z$ to one of the
endpoints of $(z+\R U)\cap(C+a\B_2^d)$ is at most
\[
 \frac{a-\ip n{z-y}}{|\ip nU|}\le4a\sqrt d .
\]
Indeed, move along the line in the direction in which $\ip n{x-y}$
increases.

Let $E$ be the event that $Z$ belongs to the corresponding interval
on $Z+\R U$ and lies within $4a\sqrt d$ of one of its endpoints.
Conditioning first on $Z$ gives
$\Prob(E)\ge(3/16)\Prob\{\dist(Z,\partial C)\le a\}$.
On the other hand, given $U$ and the orthogonal projection of $Z$
onto $U^\perp$, the interval is fixed, possibly empty, and $\ip UZ$
has law $N(0,\tau^2)$. The two end portions have total length at most
$8a\sqrt d$. Hence $\Prob(E)\le8a\sqrt d/(\tau\sqrt{2\pi})$, and
$128/(3\sqrt{2\pi})<18$ gives the assertion.
\end{proof}

\subsection{The effect of deleting one point}

For $X_i\notin F_*$, we would like to rule out small positive
values of $\ip{Ax^*}{X_i-x^*}$. If $x^*$ were determined by
the remaining points alone, conditioning on them would reduce
the case $Ax^*\ne0$ to a one-dimensional Gaussian estimate.
This suggests replacing $x^*$ by the solution of the VI on
the convex hull of those points. We shall see that the resulting
estimate controls \emph{both} quantities in~\eqref{geom}.

It is convenient to rescale first. Fix $0<\delta<1$ and let
$R$ and $t$ be as in Theorem~\ref{main}. Put $Y_i=X_i/R$
and $K'=K/R$.
Denote by $y_i$ the solution of the VI with operator $A$ on
$K'_{-i}=\conv\{Y_j:j\ne i\}$. This solution is a measurable function of the
remaining points by the continuity observation in Section~\ref{sec:questions}. In
particular, $y_i$ and $Y_i$ are independent.

\begin{lemma}\label{event}
With probability at least $1-\delta$, we have simultaneously
\begin{align}
 &\max_{1\le i\le m}\norm{Y_i}\le1/2,\qquad
       \dist(0,\partial K')\ge t, \label{size}\\
 &|\ip{Ay_i}{Y_i-y_i}|\ge t\norm{Ay_i}\qquad(1\le i\le m).\label{delete}
\end{align}
On the same event $K'$ is full-dimensional and every nonempty proper face is a
simplex containing no sample points other than its vertices.
\end{lemma}
\begin{proof}
Put $u=\log(3m/\delta)$. Since $\E\exp(\norm{g_i}^2/4)=2^{d/2}$,
\[
 \Prob\Big\{\max_{1\le i\le m}\norm{g_i}>2\sqrt{d+u}\Big\}
 \le m 2^{d/2}e^{-d-u}\le\delta/3 .
\]
Outside this event $\norm{X_i}\le1+2\sigma\sqrt{1+u/d}\le R/2$ for all $i$.

To deal with the second event in~\eqref{size}, put
$\bar g=m^{-1}\sum_{i=1}^m g_i$. The vector $\bar g$ and the list
$(g_i-\bar g)_{i=1}^m$ are jointly Gaussian and have zero cross-covariance,
hence are independent. Given the list, $K$ is a fixed polytope translated
by $\sigma\bar g/\sqrt d$. Applying Lemma~\ref{strip} to the negative of
this translation with $\tau=\sigma/\sqrt{md}$ and $a=Rt$, we obtain
\[
 \Prob\{\dist(0,\partial K')<t\}
 \le \frac{18Rt\,d\sqrt m}{\sigma}
 =\frac{\delta}{3}\sqrt{\frac dm}\le\frac{\delta}{3}.
\]

As for~\eqref{delete}, fix $i$ and condition on all points except $Y_i$.
For $Ay_i=0$ there is nothing to prove. Otherwise
$\ip{Ay_i}{Y_i-y_i}/\norm{Ay_i}$ is Gaussian with standard deviation
$\sigma/(R\sqrt d)$. Whatever its mean, the probability of its falling
in $(-t,t)$ is at most $2tR\sqrt d/(\sigma\sqrt{2\pi})$. Summing over
$i$ gives at most $mtR\sqrt d/\sigma=\delta/54$. Adding the three
failure probabilities gives the required bound. Finally, absolute
continuity implies that almost surely every set of at most $d+1$ sample
points is affinely independent. The assertion on the faces follows.
\end{proof}

\subsection{Proof of Theorem~\ref{main}}\label{sec:proof-smoothed}

Consider what happens to the solution on deleting $Y_i$. If it does not
change,~\eqref{delete} gives information on the original linear form. If it does
change, the same inequality tells us how far the solution must have moved.

\begin{proof}
On the event of Lemma~\ref{event}, the diameter of $K'$ is at most one. Denote by
$y^*=x^*/R$ the solution on $K'$ and by $F_*$ the corresponding solution
face. Since $0<t<1$, the choice
\[
                    \eta=\frac{t^2}{2L^2}
\]
satisfies $0<\eta\le t$. We verify~\eqref{geom} with this choice.
For $0\in K'$ this follows at once from~\eqref{size}, since $y^*=0$, $F_*=K'$ and
$t\B_2^d\subseteq K'$. Let now $0\notin K'$. A point of $K'$ closest to zero is
on the boundary, so all points of $K'$ have norm at least $t$. In particular
$\norm{Ay_i}\ge\norm{y_i}\ge t$ and $Ay^*\ne0$, whence $F_*$ is a proper face.

\emph{The gap.} Let $Y_i\notin F_*$. Every representation of $y^*$ as a convex
combination of generators uses only points of the face. Thus $y^*$ is feasible
for the restricted problem and still solves it. By uniqueness $y_i=y^*$,
and~\eqref{delete} together with the sign given by the VI implies
\[
 \ip{Ay^*}{Y_i-y^*}\ge t\norm{Ay^*}\ge t^2 .
\]
This proves the first relation in~\eqref{geom}.

\emph{The radius.} For a singleton face the assertion is immediate. Otherwise
$F_*$ is a simplex of positive dimension. Let $Y_i$ be one of its vertices and
$F_i$ the opposite facet. Fix $q\in F_i$. Since $q\in K'_{-i}$ we have
$\ip{Ay_i}{y_i-q}\le0$, whereas $\ip{Ay^*}{y_i-q}\ge0$ since $q\in F_*$.
Subtracting and using strong monotonicity gives
\begin{align*}
 \norm{y_i-y^*}^2
 &\le\ip{A(y_i-y^*)}{y_i-y^*}
 \le\ip{A(y_i-y^*)}{q-y^*}
 \le L\norm{y_i-y^*}\,\norm{q-y^*}.
\end{align*}
Thus the change in the solution is at most $L$ times the distance from $y^*$ to
$F_i$. To bound it from below, recall that $\ip{Ay^*}{Y_i-y^*}=0$.
By~\eqref{delete},
\begin{align*}
 t^2 &\le |\ip{Ay_i}{Y_i-y_i}|\\
 &\le |\ip{A(y_i-y^*)}{Y_i-y_i}|+|\ip{Ay^*}{y^*-y_i}|\\
 &\le 2L\norm{y_i-y^*}\le 2L^2\norm{q-y^*},
\end{align*}
where in the last line we used~\eqref{size}. Every point on the relative boundary
of $F_*$ belongs to one of the facets $F_i$ and hence is at distance at least
$\eta$ from $y^*$. This proves the second relation in~\eqref{geom}, including
$y^*\in\operatorname{relint} F_*$.

Returning to the original scale multiplies all iterates and the solution
by $R$. In fact, the minimization in~\eqref{fw} is unchanged by multiplying
the linear form by a positive constant, so the trajectories on $K'$ and
$K$ correspond under this scaling. Hence
$\kap(K,A)=R\kap(K',A)$. With $\eta=t^2/(2L^2)$ we have
\[
 \frac{16L^2}{\eta}=32L^4t^{-2},\qquad
 \frac{8L^{7/2}}{\eta}=16L^{11/2}t^{-2}.
\]
Proposition~\ref{det} now gives $\kap(K,A)\le P$.
The probability bounds used in the proof are independent of the
prescribed centers.
\end{proof}

\Needspace{9\baselineskip}

\section{A bound on the partial sums of the oracle answers}\label{sec:geometry}

Let us now turn to Theorem~\ref{thm:gauss}. As we shall see in
Section~\ref{sec:gauss}, with high probability the Gaussian polytope contains a
ball about zero of radius of order $d^{-1/2}$ and has bounded diameter. Thus for
symmetric $A$ the bound $O_{\lambda,L}(\sqrt d)$ on $\kap(K,A)$ follows already
from Proposition~\ref{det} by rescaling. For general $A$ this argument raises the
reciprocal of the radius to the power $q_L+1$. Where could one gain the missing
powers?

Recall that for a list of $n$ answers the contribution of $J$ in
\eqref{obstruction} depends on the order in which the answers are
given. For $u_1,\ldots,u_n\in K$ write
\[
 D=\sum_{i=1}^n u_i,\qquad
 \os_J=\sum_{1\le i<j\le n}\ip{Ju_i}{u_j}.
\]
Reversing the list preserves $D$ and changes the sign of $\os_J$.
On the other hand, the contribution of $S$ contains the term
$\ip{SD}D/2\ge\norm D^2/2$. We can use half of this lower bound
to compensate for the contribution of $J$. We shall therefore
assume that, for some $q,H\ge1$ and every such list,
\begin{equation}\label{area}
 |\os_J|\le\tfrac14\norm D^2+Hn^2/q .
\end{equation}
For $K\subset R\B_2^d$ this always holds with $q=1$ and
$H=\max\{1,LR^2/2\}$. In the Gaussian case we shall be able to
take $q=w(X)^{-2}$, which is of order $d$, keeping $H$ bounded.

\begin{prop}[Cycling bound for ordered increments]\label{prop:geometric}
Let $K\subseteq\R^d$ be a convex body, assume~\eqref{op} and~\eqref{area}, and
suppose that
\[
 (r/\sqrt q)\B_2^d\subseteq K\subseteq R\B_2^d,\qquad r>0.
\]
Then for every choice of the minimizers in
\[
 z_0=0,\qquad v_k\in\argmin_{v\in K}\ip{Az_k}v,\qquad
 z_{k+1}=z_k+v_k
\]
we have $\sup_{k\ge1}\norm{z_k}\le C\sqrt q$, where $C$ depends only
on $r,R,L,H$.
\end{prop}

Suppose the partial sums reach a point far from zero. The ball
contained in $K$ gives a lower bound on the absolute value of the
minimum of the linear form at this point. To use this observation
over many successive calls, we shall show that a moving average of
the partial sums stays close to the point for a sufficiently long
time. The main step is to find a length of the averaging interval
for which the successive averages move sufficiently little.

\begin{proof}
Fix $N\ge1$ and stop the run at an index $b\le N$ at which
$M=\max_{0\le j\le N}\norm{z_j}$ is attained. We may assume $M>0$.
Let us count time from the stopping point by putting
\[
 y_t=z_{\min\{b,\max\{0,b+t\}\}},\qquad u_t=y_{t+1}-y_t
 \qquad(t\in\mathbb Z).
\]
Thus $\norm{y_0}=M$ and $u_t\in K$, since $0\in K$. For $t<0$ set
$h_t=-\min_{v\in K}\ip{Ay_t}v$ and for $t\ge0$ put $h_t=0$.
Then $\ip{Ay_t}{u_t}=-h_t$ for all $t$, including the two constant
parts of the sequence. Moreover,
\begin{equation}\label{score-ball}
 h_t\ge r\norm{Ay_t}/\sqrt q\ge r\norm{y_t}/\sqrt q\qquad(t<0).
\end{equation}

\smallskip\noindent\emph{The contribution of a block.}
For an integer $s\ge1$ write $D_s(t)=y_{t+s}-y_t$,
$V_s(t)=D_s(t)/s$ and denote by $\Omega_s(t)$ the sum $\os_J$
for $u_t,\ldots,u_{t+s-1}$. Evaluating all $s$ increments against
the linear form at $y_t$ gives
\[
 \sum_{i=0}^{s-1}h_{t+i}+\tfrac12\ip{SD_s(t)}{D_s(t)}
 =-\ip{Ay_t}{D_s(t)}+\tfrac12\sum_{i=0}^{s-1}\ip{Su_{t+i}}{u_{t+i}}
 -\Omega_s(t).
\]
Since $V_s(t)\in K$ and $\norm{y_t}\le M$, we obtain for $t<0$,
with $C_0=LR^2/2$,
\begin{equation}\label{window}
 \sum_{i=0}^{s-1}h_{t+i}+\tfrac12\norm{D_s(t)}^2
 \le\min\{s h_t,LM\norm{D_s(t)}\}+C_0s+|\Omega_s(t)|.
\end{equation}

We shall use both bounds in the minimum. To sum over the starting
times of the blocks, let $T\ge1$ and put $w_t=e^{t/T}$. Write
\[
 Q=\sum_t w_t h_t,\qquad E_s=\sum_t w_t\norm{V_s(t)}^2,\qquad
 F_s=s^{-2}\sum_t w_t|\Omega_s(t)|.
\]
All three sums are over the integers and their summands vanish for
$t\ge0$. The advantage of these weights is that shifting the
starting time by $i$ simply gives a factor $e^{-i/T}$. In particular,
\[
 \sum_{t<0}w_t\sum_{i=0}^{s-1}h_{t+i}=s\beta_s Q,\qquad
 \beta_s=\frac1s\sum_{i=0}^{s-1}e^{-i/T}\ge1-\frac{s}{2T}.
\]
Using the first bound in~\eqref{window} and $\sum_{t<0}w_t\le T$
gives the first inequality below. The second follows from~\eqref{area}.
\begin{equation}\label{E}
 E_s\le Q/T+2C_0T/s+2F_s,\qquad F_s\le E_s/4+HT/q .
\end{equation}
Using instead the second bound in~\eqref{window} and applying
\eqref{area} and Cauchy--Schwarz, we get
\begin{equation}\label{mass}
 \beta_s Q\le LM\sqrt{TE_s}+C_0T+HsT/q .
\end{equation}

\smallskip\noindent\emph{Choosing the length of the block.}
For $s\ge q$, the two inequalities in~\eqref{E} leave a term of
order $T/q$ in the bound on $E_s$. We shall see that by considering $n$ successive
lengths we can reduce this term to order $T/(nq)$ for at least one
of them.

Write $V_s^+(t)=V_s(t+s)$. Since $2V_{2s}=V_s+V_s^+$ and
$\sum_t w_t\norm{V_s^+(t)}^2=e^{-s/T}E_s$, the parallelogram
identity gives
\[
 \sum_t w_t\norm{V_s(t)-V_s^+(t)}^2\le4(E_s-E_{2s}).
\]
Precisely this difference of averages occurs when we split the
ordered sum at the midpoint. Indeed, by skew-symmetry,
\[
 \Omega_{2s}(t)=\Omega_s(t)+\Omega_s(t+s)
       +s^2\ip{JV_s(t)}{V_s^+(t)-V_s(t)} .
\]
Thus, by Cauchy--Schwarz,
\[
 F_{2s}\le\tfrac12 F_s+\tfrac L2\sqrt{E_s(E_s-E_{2s})}
 \le\tfrac12 F_s+\tfrac18 E_s+\tfrac{L^2}2(E_s-E_{2s}).
\]
Fix $n\ge2$ and let $s_j=2^j\lceil q\rceil$. Sum the last inequality
for $s=s_j$, $0\le j\le n-2$.
The last differences telescope, whence
\[
 \sum_{j=0}^{n-1}F_{s_j}
 \le 2F_{s_0}+\tfrac14\sum_{j=0}^{n-1}E_{s_j}+L^2E_{s_0}.
\]
By~\eqref{E}, $E_{s_0}+F_{s_0}\le C(Q/T+T/q)$. Summing the first
inequality of~\eqref{E} over the $n$ lengths, we can now absorb
half the sum of the $E_{s_j}$ on the left. Since
$\sum_{j=0}^{n-1}1/s_j\le2/q$, at least one of these lengths satisfies
\begin{equation}\label{fine}
 E_s\le C\left(\frac QT+\frac{T}{nq}\right).
\end{equation}
Here and in what follows $C$ may change from line to line and
depends only on $r,R,L,H$.

\smallskip\noindent\emph{The terminal point.}
Fix $B\ge2$ to be chosen sufficiently large and put $n=\lceil B^2\rceil$.
We may assume $M\ge B\,2^n\sqrt q$, since otherwise the desired bound
already holds. Take $T=BM\sqrt q$. Then every length under
consideration satisfies $s\le2^n q\le T/B^2$. For the length in
\eqref{fine} we thus have
\[
 TE_s\le C(Q+M^2),\qquad \beta_s\ge1/2,\qquad T\le M^2,\qquad sT/q\le M^2.
\]
Substitution in~\eqref{mass} gives
$Q\le C(M\sqrt{Q+M^2}+M^2)$. Consequently $Q\le CM^2$ and
$TE_s\le CM^2$, independently of $B$.

Consider now the averages $p_t=s^{-1}\sum_{i=0}^{s-1}y_{t+i}$.
By our extension beyond the stopping time, $p_0=y_0$. Since
$p_{t+1}-p_t=V_s(t)$, Cauchy--Schwarz gives, for $-\alpha T\le t\le0$,
\[
 \norm{p_t-p_0}^2\le\alpha T e^\alpha E_s\le C\alpha e^\alpha M^2 .
\]
We can therefore fix $\alpha>0$, independently of $B$, so small that
$\norm{p_t}\ge M/2$ throughout this interval. For $B$ sufficiently
large, $s\le\alpha T/2$. For every integer $t\in[-\alpha T,-s]$
all terms of the average precede the stop, so~\eqref{score-ball} gives
\[
 \frac1s\sum_{i=0}^{s-1}h_{t+i}\ge r\norm{p_t}/\sqrt q
 \ge rM/(2\sqrt q).
\]
There are at least $\alpha T/2$ such integers and their weights are
at least $e^{-\alpha}$. Hence
$Q\ge\beta_s Q\ge e^{-\alpha}\alpha rTM/(4\sqrt q)
=e^{-\alpha}\alpha rBM^2/4$, contradicting $Q\le CM^2$ for large
enough $B$. The bound on $M$ is independent of $N$.
\end{proof}

\section{How the section radius enters the bound}\label{sec:sections}

The assumption~\eqref{area} concerns lists of arbitrary length, whereas the
polytope at our disposal is given by just $m$ points. Can we verify the
assumption by considering only short lists of \emph{distinct} generators? We
shall see that this is indeed possible. Two observations are needed. The first
relates the total weights of the generators to the displacement, and the second
accounts for the order in which the weights were assigned.

Let $X:\R^m\to\R^d$ be onto, $m>d$, with columns $X_1,\ldots,X_m$. Put
$K=X\Delta_{m-1}$ and $w=w(X)$ as in Section~\ref{sec:perspective}. If
$p,p^\prime\in\Delta_{m-1}$ give the same point of $K$, their difference belongs
to $\ker X$, so that $\norm{p-p^\prime}\le w\lVert p-p^\prime\rVert_1\le2w$. To
allow for different images we introduce
\[
 \nu=\nu_X=\min_{\norm u=1}\norm{X^\top u}>0,\qquad
 \Xi=\Xi_X=\frac{1+\sqrt m\,w}{\nu}.
\]

\subsection{Representations of nearby points}

Write $b\in\R^m$ as $b=b_0+b_1$, $b_0\in\ker X$, $b_1\perp\ker X$. The first
component is controlled by the section radius and the second by the smallest
singular value $\nu$. Indeed, $\norm{b_1}\le\norm{Xb}/\nu$ and $\lVert
b_1\rVert_1\le\sqrt m\,\norm{b_1}$, whence
\begin{equation}\label{fiber}
 \norm b\le w\lVert b_0\rVert_1+\norm{b_1}
 \le w\lVert b\rVert_1+\Xi\norm{Xb}.
\end{equation}
In particular, for a representation $x=Xp$, $p\in\Delta_{m-1}$, involving at most
$k$ columns, Cauchy--Schwarz and~\eqref{fiber} give
\begin{equation}\label{few}
 \frac1{\sqrt k}\le\norm p\le w+\Xi\norm x.
\end{equation}
As long as $k\le1/(4w^2)$, no convex combination of $k$ columns can therefore
have norm less than $1/(2\Xi\sqrt k)$. Applied to the successive answers of a
vertex oracle, this gives a lower bound on the error. We next use the very same
inequality~\eqref{fiber} to derive an upper bound.

\subsection{Replacing repetitions by a random order}

Knowing the total weight assigned to each column determines the displacement $D$.
To compute $\os_J$, however, we also need to know how much of the weight of
column $i$ precedes how much of the weight of column $j$. For a list without
repetitions this information is contained in the upper triangle of a matrix.

For an ordered list $I$ of distinct indices let $X_I$ denote the
corresponding submatrix. Given a matrix $M\in\R^{d\times d}$, write
$U_I(M)$ for the strictly upper triangular part of
\[
 P_I(M)=\big(\ip{MX_i}{X_j}\big)_{i,j\in I}
\]
in the order specified by $I$. For an integer $s\ge1$ put
\[
 \tau_s(X,M)=\max_{|I|\le s}\op{U_I(M)},
\]
where the maximum is over the subsets and all their orderings.
Reversing the order interchanges the strict upper and lower triangles
up to a permutation of the coordinates. Since $P_I(M^\top)=P_I(M)^\top$,
we have $\tau_s(X,M^\top)=\tau_s(X,M)$ and in particular
$\tau_s(X,J)\le\tau_s(X,A)$ for $J=(A-A^\top)/2$.

We first take $M=J$. The following estimate involves matrices of size
at most $2s$, irrespective of the length of the original list.

\begin{lemma}\label{reduce}
For any $u_1,\ldots,u_n\in K$ and any integer $1\le s\le m$,
the displacement $D$ and the sum $\os_J$ from
Section~\ref{sec:geometry} satisfy
\begin{equation}\label{area-width}
 |\os_J|\le \tau_{2s}(X,J)
 \left(\Xi\norm D+\left(w+\frac1{\sqrt s}\right)n\right)^2 .
\end{equation}
\end{lemma}
\begin{proof}
Write $u_\ell=\sum_{i=1}^m b_{\ell i}X_i$ with
$b_{\ell i}\ge0$ and $\sum_i b_{\ell i}=1$. Put
$c_i=\sum_{\ell=1}^n b_{\ell i}$. Thus $D=Xc$ and $\lVert c\rVert_1=n$.

Let us assign to each column of positive total weight a \emph{single} time, drawn
from the distribution of its weight over the list. That is, independently for $i$
with $c_i>0$, draw $T_i$ with $\Prob\{T_i=\ell\}=b_{\ell i}/c_i$. Order these
indices by increasing $T_i$, resolving ties by independent continuous uniform
marks. For the resulting order $\pi$ we claim that
\begin{equation}\label{randomorder}
 \os_J=\E\sum_{i\prec_\pi j} c_i c_j\ip{JX_i}{X_j}.
\end{equation}
Indeed, for $i\ne j$ and $\ell<\ell'$ the expected coefficient contributed by the
event $T_i=\ell$, $T_j=\ell'$ is $c_ic_j\Prob\{T_i=\ell,T_j=\ell'\}=b_{\ell
i}b_{\ell' j}$. These are exactly the coefficients in the expansion of $\os_J$. A
tie contributes zero in expectation, since either order is equally likely and the
two pairings have opposite signs. The diagonal pairings vanish identically.

We may assume $c\ne0$. Let us now use a second order, that of decreasing $c_i$,
to partition the positive coordinates into sets $I_1,\ldots,I_f$ of size $s$,
except possibly for the last one. Fix a realization of $\pi$. The terms with
$i\in I_a$, $j\in I_b$ in~\eqref{randomorder} are obtained by restricting the
triangular matrix on $I_a\cup I_b$, in the order induced by $\pi$, to the
indicated rows and columns. Their sum is bounded in absolute value by
$\tau_{2s}(X,J)\norm{c_{I_a}}\norm{c_{I_b}}$. Summing and taking expectations
gives
\[
 |\os_J|\le\tau_{2s}(X,J)\Big(\sum_{a=1}^f\norm{c_{I_a}}\Big)^2 .
\]
For $a\ge2$ every coordinate in $I_a$ is at most the average of those in
$I_{a-1}$, so $\norm{c_{I_a}}\le\lVert c_{I_{a-1}}\rVert_1/\sqrt s$. Estimating
the first term by $\norm c$ and invoking~\eqref{fiber}, we get
\[
 \sum_{a=1}^f\norm{c_{I_a}}\le\norm c+\frac{\lVert c\rVert_1}{\sqrt s}
 \le\Xi\norm D+(w+s^{-1/2})\lVert c\rVert_1 .
\]
Together with the preceding inequality this proves~\eqref{area-width}.
\end{proof}

\subsection{An estimate for the Frank--Wolfe constant}

In~\eqref{area-width} take $s$ at least a fixed multiple of $w^{-2}$. The
coefficient of the total weight inside the parentheses is then of order $w$. Thus
we obtain~\eqref{area} with $q=w^{-2}$ as soon as the coefficient of $\norm D^2$
can be made at most $1/4$. For symmetric $A$ this last requirement is vacuous.

\begin{prop}\label{prop:width}
Suppose that \eqref{op} holds, $0<w\le1/\sqrt8$, $\Xi\le G$ for some $G\ge1$, and
\[
 rw\B_2^d\subseteq K\subseteq R\B_2^d,\qquad
 \tau_{2s}(X,J)\le\frac1{8G^2}
 \quad\text{for some integer }\delta w^{-2}\le s\le m,
\]
where $0<r,\delta\le1$. Then every run of \eqref{fw} with $F(x)=Ax$ and
$\gamma_k=1/(k+1)$ satisfies
\begin{equation}\label{widthrate}
 \norm{x_k}\le C\min\left\{k^{-1/2},\frac1{kw}\right\}\qquad(k\ge1).
\end{equation}
Moreover, every run $\mathbf x$ with a vertex oracle satisfies
\begin{equation}\label{widthsharp}
 \frac c{w}\le\kappa(\mathbf x)\le\kappa_{\mathrm{FW}}(K,A)\le\frac C{w}.
\end{equation}
The constants $c,C>0$ depend only on $r,R,L,G$ and $\delta$.
\end{prop}
\begin{proof}
Put $q=w^{-2}$. Substituting $s^{-1/2}\le w/\sqrt\delta$ in Lemma~\ref{reduce}
and using $(a+b)^2\le2a^2+2b^2$, we get~\eqref{area} with
\[
 H=\max\left\{1,\frac{(1+\delta^{-1/2})^2}{4G^2}\right\}.
\]
Proposition~\ref{prop:geometric} therefore gives
$\norm{z_k}\le C\sqrt q$ for the partial sums in~\eqref{sums}. For
$k\le q$ a better estimate follows directly by summing $\ip{Az_j}{v_j}\le0$ over
$0\le j<k$. Indeed, the terms involving $S$ telescope and~\eqref{area} bounds the
sum involving $J$, giving
\[
 \tfrac12\norm{z_k}^2\le\tfrac12 LR^2 k+\tfrac14\norm{z_k}^2+Hk^2/q.
\]
Thus $\norm{z_k}\le C\sqrt k$ for $k\le q$. Division by $k$
gives~\eqref{widthrate} and taking the suprema in~\eqref{eq:kappa} gives
$\kap(K,A)\le C/w$. To see that a vertex oracle necessarily attains this order,
take $k=\lfloor q/4\rfloor\ge q/8$. The average involves at most $k$ columns,
and~\eqref{few} gives $\kappa(\mathbf x)\ge k\norm{x_k}\ge\sqrt
k/(2G)\ge1/(4\sqrt2\,G w)$.
\end{proof}

\Needspace{7\baselineskip}
\subsection{Visits in an individual window}\label{sec:each-window}

Let us now turn to Theorem~\ref{thm:windows}. In the proof of
Proposition~\ref{prop:width} we obtained $\norm{z_k}\le C\sqrt k$ for
$k\le w^{-2}$. What happens if we start counting the answers of the LMO
at time $t$? The sum of the next $k$ answers is $z_{t+k}-z_t$, and
the uniform bound on the partial sums gives only
$\norm{z_{t+k}-z_t}\le 2C/w$. In the Gaussian case, where $w$ is of
order $1/\sqrt d$, this gives a bound of order $\sqrt d$ even for a
window of just a few calls.

How can we make use of the answers preceding the window?
Suppose that the LMO returned $X_i$ at time $r<t$. We know that the
linear form given by $Az_r$ attained its minimum at $X_i$. In passing
from $Az_r$ to $Az_t$, each visit to $X_i$ contributes
$\ip{AX_i}{X_i}$ to the change in the value of the linear form at
$X_i$. Choosing $r$ to be the \emph{last} visit to $X_i$ before time
$t$, we have to account for this contribution only once. We shall
make this comparison for all distinct vertices visited in a longer
window immediately preceding the one under consideration.

Write $v_n=X_{i_n}$. For an interval $I$ of nonnegative integer times
let $b_I\in\mathbb Z_{\ge0}^m$ count the occurrences of each index in $I$.
In particular, $b_{[t,t+k)}=(N_j(t,k))_{j=1}^m$ and
$Xb_{[t,t+k)}=z_{t+k}-z_t$. Put
\[
 W=X^\top A X,\qquad D=\operatorname{diag}(W_{11},\ldots,W_{mm}),
 \qquad E=W-D .
\]
Thus $W_{ij}$ is the change in $\ip{Az_n}{X_i}$
when the oracle returns $X_j$ at time $n$. We shall use the triangular estimate
for $A$ itself. Indeed, $W_{I,I}=P_I(A)^\top$ for an ordered list $I$
of distinct indices. If $\tau_p(X,A)\le\xi$, both strict triangles of
$E_{I,I}$ have norm at most $\xi$ whenever $|I|\le p$, by transposition
and reversal of the order. In particular, $\op{E_{I,I}}\le 2\xi$.

\begin{lemma}\label{lem:individual}
Suppose $0\in K$, $0<\alpha\le D_{jj}\le\beta$ for all $j$, and $0<\theta\le1$.
There exists $\xi=\xi(\alpha,\beta)>0$ with the following property.
Suppose $\tau_p(X,A)\le\xi$ for some integer $\theta d\le p\le d$.
If a run with a vertex oracle satisfies
\begin{equation}\label{crude-count}
 \norm{b_{[t,t+k)}}^2\le C_0(d+k^2/d)\qquad(t\ge0,\ k\ge1),
\end{equation}
then it satisfies
\[
 \norm{b_{[t,t+k)}}^2\le C(k+k^2/d)\qquad(t\ge0,\ k\ge1),
\]
where $C$ depends only on $\alpha,\beta,\theta,C_0$.
\end{lemma}

\begin{proof}
Choose $a=\lceil 8\beta/\alpha\rceil$ and then $0<\xi\le1$ so that
\begin{equation}\label{window-xi}
 \xi(5+2\sqrt a+2/\sqrt a)\le\alpha/8 .
\end{equation}
For an arbitrary finite horizon $N\ge1$, let
\[
 B_N=\max_{\substack{I\subseteq[0,N)\text{ an interval}\\1\le |I|\le d}}
       \frac{\norm{b_I}^2}{|I|}
\]
and take a maximizing interval $T=[t,t+k)$. If $k\ge p/(a+1)$,
\eqref{crude-count} gives $B_N\le C_0((a+1)/\theta+1)$. Otherwise put
$P=[\max\{0,t-ak\},t)$. The indices in $P\cup T$ then number at most
$(a+1)k\le p$. We have $\norm{b_T}^2=B_Nk$ and $\norm{b_P}^2\le B_Nak$.

\smallskip\noindent\emph{A lower bound from repeated visits.}
Write $s(n)=X^\top A z_n$ and $\zeta_n=\min_j s_j(n)$.
By~\eqref{fw}, $s_{i_n}(n)=\zeta_n$, even at $n=0$, since $s(0)=0$.
For $r\le n$ we have $s(n)-s(r)=W b_{[r,n)}$. If $t\ge ak$,
choose $r_*\in P$ with $\zeta_{r_*}=\max_{r\in P}\zeta_r$. If $t<ak$, take
$r_*=0$. Put $h=\zeta_{r_*}$ and $\bar \zeta_T=k^{-1}\sum_{n\in T}\zeta_n$.
Every vertex selected in $T$ had value at least $h$ at time $r_*$.
Updating its value to the time of selection and summing gives
\[
 k(\bar \zeta_T-h)\ge
 b_T^\top W b_{[r_*,t)}+\sum_{t\le r<n<t+k}W_{i_n i_r}.
\]
The diagonal contribution to the first term is nonnegative, and the
remainder is bounded below by
$-2\xi\norm{b_T}\norm{b_P}\ge-2\xi\sqrt a\,B_Nk$.
The diagonal in the double sum contributes at least
\[
 \alpha\sum_j\binom{b_T(j)}2=\frac{\alpha}2\,k(B_N-1).
\]
To estimate the off-diagonal contribution, choose independently for
each index in $T$ one of its occurrences uniformly and order the indices
by these times. In this order evaluate the strictly lower triangular
part of $E$ on $b_T$ on both sides, restricting to the indices used.
Its expectation is exactly the off-diagonal sum. Indeed, for two
distinct indices $i,j$ each pair of occurrences has probability
$1/(b_T(i)b_T(j))$, which cancels the two weights. The absolute value
is at most $\xi\norm{b_T}^2$ in every order. Thus
\begin{equation}\label{lower-score}
 \bar \zeta_T-h\ge\frac{\alpha}2(B_N-1)-(1+2\sqrt a)\xi B_N .
\end{equation}
If $t<ak$, then $h=0$ and $\zeta_n\le0$ since $0\in K$. In this case
\eqref{lower-score} and~\eqref{window-xi} already give $B_N\le 4/3$.

\smallskip\noindent\emph{An upper bound from the preceding window.}
Let now $t\ge ak$, $Q=\operatorname{supp}b_P$ and $q=|Q|$.
Since $(ak)^2\le q\norm{b_P}^2\le qB_Nak$, we have $q\ge ak/B_N$.
For $j\in Q$ let $\ell_j$ be its last occurrence in $P$.
At that time $s_j(\ell_j)=\zeta_{\ell_j}\le h$. For $n\in T$, comparing
the minimum with the mean of the values at these $q$ vertices gives
\[
 \zeta_n-h\le\frac1q\sum_{j\in Q}
 \left[(Wb_{[\ell_j,t)})_j+(Wb_{[t,n)})_j\right].
\]
The diagonal contributes at most $\beta(1+k/q)$, since $j$ occurs just
once in $[\ell_j,t)$. The second off-diagonal contribution is bounded
in absolute value by $2\xi\norm{b_{[t,n)}}/\sqrt q\le 2\xi B_N/\sqrt a$,
since $\norm{b_{[t,n)}}^2\le B_Nk$ and $q\ge ak/B_N$.

For the first one the interval depends on $j$. We claim that
\begin{equation}\label{last-visit}
 \left|\sum_{j\in Q}\ \sum_{\ell_j\le r<t} E_{j i_r}\right|
 \le 4\xi\sqrt q\,\norm{b_P}.
\end{equation}
Independently color each index in $Q$ red or blue with equal probabilities
and keep only red rows and blue columns. Each nonzero summand survives
with probability $1/4$, since $E_{jj}=0$. Given the colors, assign time
$\ell_j$ to each red index $j$ and an independently chosen uniform
occurrence in $P$ to each blue index. Order $Q$ by increasing assigned
times. Apply the strictly upper triangular part of $E_{Q,Q}$ in this order
to $b_P$ restricted to blue indices, and sum over the red rows.
Its conditional expectation is the retained sum. Indeed, a blue index
follows $j$ with probability equal to the fraction of its occurrences
after $\ell_j$, and distinct indices cannot tie. For every realization
the absolute value is at most $\xi\sqrt q\,\norm{b_P}$ by the triangular
bound. Averaging over the colors proves~\eqref{last-visit}.

Dividing by $q$ and using $\norm{b_P}/\sqrt q\le B_N$ yields
\[
 \bar \zeta_T-h\le \beta(1+B_N/a)+(4+2/\sqrt a)\xi B_N .
\]
Combining this with~\eqref{lower-score} gives
\[
 \left(\frac{\alpha}2-\frac{\beta}a
       -\xi(5+2\sqrt a+2/\sqrt a)\right)B_N\le \beta+\frac{\alpha}2 .
\]
The coefficient of $B_N$ is at least $\alpha/4$. The resulting bound is
independent of $N$, which proves the assertion for all $k\le d$.
For $k>d$ it follows from~\eqref{crude-count} and $d\le k^2/d$.
\end{proof}

\section{The case of independent Gaussian points}\label{sec:gauss}

Let $X$ be as in Theorem~\ref{thm:gauss}. In view of
Proposition~\ref{prop:width} and Lemma~\ref{lem:individual}, our task is
now entirely geometric. We need an
upper bound on the radius of a section of $\B_1^m$, a lower bound on the radius
of a ball contained in $X\Delta_{m-1}$, and a bound on the triangular parts of
certain matrices. What makes the last requirement somewhat unusual is that we
must allow for \emph{every} ordering of the columns, including orders chosen
after observing $X$.

\subsection{Two radii associated with the Gaussian matrix}

By the estimates of Kashin and Garnaev--Gluskin for the Gelfand widths of the
crosspolytope, in the notation of~\eqref{gelfand},
\[
 c_{d+1}(\id:\ell_1^m\to\ell_2^m)
 \asymp\min\left\{1,\sqrt{\frac{\log(em/d)}{d}}\right\}
 \qquad(1\le d<m),
\]
see \citet[Theorem~1.1 and the discussion following it]{FPRU}. In our range
$m=\lceil\lambda d\rceil$, the requisite lower bound is immediate. Every subspace
of codimension at most $d$ contains a nonzero vector supported on at most $d+1$
coordinates. Normalizing its $\ell_1$-norm to one gives Euclidean norm at least
$1/\sqrt{d+1}$.

For the upper bound we need to know how well the \emph{particular} subspace $\ker
X$ performs. Let us give the short argument, using the Gaussian restricted
isometry estimate of \citet[Lemma~2 of the preprint]{HPS}. Put $s=\lfloor
c_0d/\log(em/d)\rfloor$. Taking $c_0>0$ sufficiently small ensures $d\ge
C_1s\log(em/s)$ for all large $d$. Indeed, for $a=\log(em/d)\ge1$ we have
$s\log(em/s)\le c_0d(1+\log(a/c_0)/a)$ by monotonicity. With probability at least
$1-2e^{-cd}$ we thus have
\[
  \tfrac12\norm b\le\norm{Xb}\le 2\norm b
  \qquad\text{whenever }\#\operatorname{supp} b\le s.
\]
On this event take $b\in\ker X$ and, as in the proof of Lemma~\ref{reduce},
partition its coordinates into successive sets $I_j$ of size $s$ in order of
decreasing absolute value, with the last set possibly smaller. Since $Xb=0$, we
have
\[
 \norm{b_{I_1}}\le 2\norm{X_{I_1}b_{I_1}}
 \le 4\sum_{j\ge2}\norm{b_{I_j}},\qquad
 \sum_{j\ge2}\norm{b_{I_j}}\le s^{-1/2}\lVert b\rVert_1.
\]
It follows that $\norm b\le5s^{-1/2}\lVert b\rVert_1$. Combining the bounds gives
\begin{equation}\label{random-width}
 \frac1{\sqrt{d+1}}\le c_{d+1}(\id:\ell_1^m\to\ell_2^m)
 \le w(X)\le C\sqrt{\frac{\log(em/d)}{d}}\le\frac{C_\lambda}{\sqrt d}.
\end{equation}

We turn to the ball about zero contained in $K$. Its radius, when positive, is
the minimum over $\norm u=1$ of $h_K(u)=\max_i\ip{X_i}u$. It is convenient to
estimate this support function and the smallest singular value $\nu$ of $X$ at
the same time. To this end put $Z=\sqrt d X^\top$ and $V_+=\{v\in\mathbb
S^{m-1}:v_i\ge0\}$. Gordon's comparison inequality in the form given by
\citet[Theorem~II.1(i)]{GMT},
applied to the compact sets $\mathbb S^{d-1}$ and $V_+$, gives
\[
 \Prob\left\{\min_{u\in\mathbb S^{d-1}}\max_{v\in V_+} v^\top Z u<t\right\}
 \le2\Prob\left\{\max_{v\in V_+}\ip{g}{v}-\norm h\le t\right\}
\]
where $g\in\R^m$ and $h\in\R^d$ are independent standard Gaussian vectors. Except
on an event of probability $2^{-m}$, the maximum on the right is $\norm{g_+}$.
Now $\E(g_i)_+^2=1/2$ and $\E h_j^2=1$. Thus it is here that the restriction
$\lambda>2$ enters. For any fixed $0<a_\lambda<\sqrt{\lambda/2}-1$, the
exponential moment bounds for the two sums of squares give an exponentially small
right-hand side at $t=a_\lambda\sqrt d$. Dividing by $\sqrt d$, we get
simultaneously for all unit vectors $u$
\[
 a_\lambda\le\max_{v\in V_+} v^\top X^\top u
 \le\min\left\{\norm{X^\top u},\sqrt m\,h_K(u)\right\}.
\]
Indeed, the left inequality implies $h_K(u)>0$, and $\lVert v\rVert_1\le\sqrt m$
for $v\in V_+$. Consequently $\nu\ge a_\lambda$ and $(a_\lambda/\sqrt
m)\B_2^d\subset K$. In view of~\eqref{random-width} and the chi-square tail bound
for $\max_i\norm{X_i}$, we have proved that
\begin{equation}\label{good-geometry}
 r_\lambda w(X)\B_2^d\subseteq K\subseteq2\B_2^d,\qquad
 \Xi\le G_\lambda
\end{equation}
with probability at least $1-e^{-c_\lambda d}$ for suitable $0<r_\lambda\le1$ and
$G_\lambda\ge1$.

Although we need only the lower bound on the inradius, we note that this radius,
too, is of order $d^{-1/2}$. Join zero to the facets of $K$ and apply
Carath{\'e}odory's theorem in each facet. This covers $K$ by at most $\binom md$
simplices with vertices $0,X_{i_1},\ldots,X_{i_d}$. By Hadamard's inequality each
has volume at most $2^d/d!$. If $K$ contains a ball of radius $t$, comparison of
volumes gives
\[
 (2t/\sqrt d)^d\le t^d|\B_2^d|\le |K|\le\binom md\,2^d/d!,
\]
where we have inscribed a cube in the ball. Since $d!\ge(d/e)^d$ and
$m=\lceil\lambda d\rceil$, we get $t\le C_\lambda/\sqrt d$.

\subsection{An estimate uniform in the order of the columns}

For the bound on the FW constant it suffices to control $\tau_{2s}(X,J)$.
For the visit counts we also need $\tau_{2s}(X,A)$. We give a single
estimate valid for any fixed matrix $M_0$ of bounded norm. The key is
to estimate rectangles whose row and column indices are disjoint.
The two corresponding sets of Gaussian columns are independent, and
the norm of each rectangle is unchanged by permutations of its rows
and columns. Thus the union bound will not cost a factor $(2s)!$.

\begin{lemma}\label{random}
Fix $\lambda>2$, $L\ge1$ and $0<\xi\le1$. There exist
$c,c'>0$ depending only on $\lambda,L,\xi$ such that, for every
sufficiently large $d$, there is an integer $s=s(d)$ with
$cd\le s\le d/2$ such that for every deterministic matrix
$M_0\in\R^{d\times d}$ with $\op{M_0}\le L$,
\[
 \Prob\{\tau_{2s}(X,M_0)\le\xi\}\ge1-e^{-c'd}.
\]
\end{lemma}
\begin{proof}
Let $M=8\sqrt{\lambda+1}$ and choose $0<\vartheta<1/2$ so small that
\[
 b:=\vartheta\log(81e(\lambda+1)/\vartheta)\le(\xi/(192LM))^2.
\]
Take for $p$ the largest power of two not exceeding $\vartheta d$ and put $s=p/2$.
Thus $s>\vartheta d/4$. We first settle for probability $1/2$. Specifically, we claim
that with at least this probability $\op X\le M$ and
\begin{equation}\label{rectangle}
 \op{X_V^\top M_0 X_U}\le8LM\sqrt{\ell\log(81em/\ell)/d}
\end{equation}
for all disjoint nonempty sets $U,V$ of indices with
$\ell=|U|+|V|\le p$.
For the reader's convenience, recall that a maximal $1/4$-separated subset of the
unit sphere in $\R^j$ is a $1/4$-net of cardinality at most $9^j$, as is seen by
packing balls of radius $1/8$. Replacing both arguments of a bilinear form by net
points changes its value by at most half its norm. For $X$ this gives
\[
 \Prob\{\op X>M\}\le2\cdot9^{d+m}\exp(-dM^2/8)<1/4
\]
for large $d$, since $\sqrt d\,\ip{Xv}{u}$ is standard Gaussian for fixed unit
vectors $v,u$. In fact, the displayed probability bound is exponentially small in
$d$.

Consider disjoint $U,V$ as above and fixed unit vectors
$u\in\R^{|U|}$ and $v\in\R^{|V|}$. Conditional on $X_Uu$, the
vector $X_Vv$ has law $N(0,\id_d/d)$. Thus on $\{\norm{X_Uu}\le M\}$,
\[
 \Prob\big\{|\ip{M_0X_Uu}{X_Vv}|>t\,\big|\,X_Uu\big\}
 \le2\exp(-dt^2/(2L^2M^2)).
\]
Set $t=4LM\sqrt{\ell\log(81em/\ell)/d}$. Since $\op X\le M$ implies
$\norm{X_Uu}\le M$, a union bound over the two nets, the sets of
$\ell$ indices and their partitions bounds the probability that
$\op X\le M$ and~\eqref{rectangle} fails at this size by
\[
 2\binom m\ell 2^\ell 9^\ell\exp(-8\ell\log(81em/\ell))
 \le2\exp(-7\ell\log(81em/\ell)).
\]
Summing over $2\le\ell\le p$ gives less than $1/4$, proving the claim.

Fix a realization with these properties. Take any ordered list $I$ of $p$ indices. Bisect
the list, retain the upper right rectangle of $P_I(M_0)$ and repeat the
operation on each of the two diagonal squares. Every entry strictly above the
diagonal is retained exactly once. At level $j$ the rectangles have mutually
disjoint row sets and mutually disjoint column sets. The norm of their sum is
therefore the maximum of their norms, each bounded by~\eqref{rectangle} with
$\ell=p/2^j$. Summing over levels gives
\[
 \op{U_I(M_0)}\le 8LM\sqrt b\sum_{j\ge0}2^{-j/2}(1+j)
 \le96LM\sqrt b\le\xi/2 .
\]
Indeed, $x\log(81em/x)$ increases for $x\le m$, so that for
$\ell=p/2^j$ we have $\ell\log(81em/\ell)/d\le 2^{-j}b(1+j)$. The argument works
simultaneously for every order since~\eqref{rectangle} holds for every disjoint pair
of subsets. A shorter list can be extended to length $p$ and the resulting matrix
compressed to the original indices.

It remains to pass from probability $1/2$ to the probability in the statement.
Let $X$ be as above and $\lVert Y-X\rVert_{\mathrm F}\le h_0=\xi/(6LM)$. Then
$\op Y\le2M$. For every ordered list the Frobenius norm of the difference of the
two full pairing matrices is at most
\[
 L\big(\op{X_I}+\op{Y_I}\big)\lVert X_I-Y_I\rVert_{\mathrm F}\le3LM h_0=\xi/2.
\]
Deleting entries can only decrease the Frobenius norm, which dominates the
operator norm. Thus $\tau_{2s}(Y,M_0)\le\xi$ throughout this neighborhood. In the
standard Gaussian coordinates $\sqrt d X$ its radius is $h_0\sqrt d$. Since the original set has measure at least $1/2$, the Gaussian
isoperimetric inequality of \citet[Theorem~3.1]{Borell} bounds the
measure of the complement of this neighborhood by $e^{-dh_0^2/2}$.
\end{proof}

\subsection{Accuracy and the number of distinct answers}

Proposition~\ref{prop:width} now gives the order of the FW constant. Recall,
however, that its lower bound was obtained at a single time of order $w^{-2}$. To
get a lower bound at \emph{every} time up to $d$, we shall use the fact that the
coefficients of $kx_k$ for a vertex oracle are integers.

\begin{proof}[Proof of Theorem~\ref{thm:gauss} and \eqref{final-width}]
Let~\eqref{random-width}, \eqref{good-geometry} and the conclusion of
Lemma~\ref{random} with $M_0=J$ and $\xi=1/(8G_\lambda^2)$ hold simultaneously. For large $d$
the probability of this event is at least $1-e^{-cd}$, $c=c(\lambda,L)>0$. Since
$w^{-2}\le d+1$ and $s\ge c_{\lambda,L,\xi}d$, we can take a fixed $\delta>0$ in
the condition $s\ge\delta w^{-2}$. Also $w\le1/\sqrt8$ for large $d$.
By~\eqref{good-geometry} the origin is interior to $K$ and by~\eqref{op} it is
the unique solution. Applying Proposition~\ref{prop:width}
and~\eqref{random-width} proves~\eqref{rate} and, for vertex
oracles,~\eqref{final-width}.

Now $z_k=Xb$ for a vertex oracle, where $b_i$ are nonnegative integers adding up
to $k$. The vector $b$ may depend on $X$. Let us look first at a fixed such
vector. We have $\norm b^2\ge k$ and $Xb\sim N(0,\norm b^2\id_d/d)$. Thus for
$0<a<1$ the chi-square lower tail bound gives
\[
 \Prob\{\norm{Xb}\le a\norm b\}\le(\sqrt e\,a)^d.
\]
The important point is that there are only $\binom{m+d}{d}\le2^{m+d}$ possible
count vectors of mass at most $d$, however many orders give rise to them. Taking
$a=2^{-(\lambda+3)}/\sqrt e$ and summing the probabilities over the nonzero
vectors in this collection gives, with probability at least $1-e^{-cd}$,
\begin{equation}\label{integer}
 \norm{Xb}\ge a\norm b
 \qquad\left(b\in\mathbb Z_{\ge0}^m,\quad 1\le\sum_{i=1}^m b_i\le d\right).
\end{equation}
We may now substitute the actual counts. Dividing by $k$ gives $\norm{x_k}\ge
a/\sqrt k$ simultaneously for $1\le k\le d$ and every vertex oracle.
\end{proof}

Let us next ask how many columns are needed to represent the point returned after
$k$ calls, even if we are free to choose a new representation of this point.

\begin{proof}[Proof of Corollary~\ref{cor:visits}]
On the event just considered let $p\in\Delta_{m-1}$ be any vector with $Xp=x_k$.
By~\eqref{fiber}, \eqref{random-width}, \eqref{good-geometry} and~\eqref{rate},
\[
 \norm p\le w(X)+\Xi\norm{x_k}
 \le C_{\lambda,L}\big(d^{-1/2}+k^{-1/2}\big).
\]
Since $1\le\sqrt{\#\operatorname{supp}p}\,\norm p$, every such representation
involves at least $c_{\lambda,L}\min\{k,d\}$ columns. For the empirical
distribution $p_k$ of a vertex oracle the support size is at most $\min\{k,m\}$,
so that $\norm{p_k}^2\ge\max\{1/k,1/m\}$. Multiplying the upper and lower bounds
on $\norm{p_k}^2$ by $k^2$ gives~\eqref{visits}.
\end{proof}

To extend the estimate for visits to arbitrary starting times, we use
Lemma~\ref{lem:individual}. The two inputs are a bound on the full
trajectory and an estimate on small triangular matrices.

\begin{proof}[Proof of Theorem~\ref{thm:windows}]
On the event used to prove Theorem~\ref{thm:gauss}, put
$b=b_{[t,t+k)}$. Applying~\eqref{fiber} to $Xb=z_{t+k}-z_t$ gives
\[
 \norm b\le w(X)k+\Xi\norm{z_{t+k}-z_t}
 \le C_{\lambda,L}\big(k/\sqrt d+\sqrt d\big).
\]
Here we used~\eqref{random-width}, \eqref{good-geometry} and
$\sup_n\norm{z_n}\le C\sqrt d$. This proves~\eqref{crude-count}
simultaneously for all the windows in every run with a vertex oracle.

With probability at least $1-e^{-cd}$ we also have
$1/2\le\norm{X_j}^2\le2$ for all $j$ by the chi-square bounds.
Thus $1/2\le W_{jj}=\ip{AX_j}{X_j}\le 2L$ by~\eqref{op}. Take
$\xi$ from Lemma~\ref{lem:individual} for $\alpha=1/2$ and $\beta=2L$.
By Lemma~\ref{random} with $M_0=A$, on a further event of probability
at least $1-e^{-cd}$ we have $\tau_p(X,A)\le\xi$ for some $p=2s$
between $\theta d$ and $d$, where $\theta>0$ depends only on $\lambda,L$.
Intersecting the events and applying Lemma~\ref{lem:individual} yields
\[
 \max\{k,k^2/m\}\le\norm b^2\le C_{\lambda,L}(k+k^2/d).
\]
The lower bounds follow from integrality and Cauchy--Schwarz. Finally,
$k^2\le V(t,k)\norm b^2$ and $V(t,k)\le\min\{k,m\}$ give the second
assertion of~\eqref{visits-windows}.
\end{proof}

\subsection{The first \texorpdfstring{$o(d)$}{o(d)} steps}\label{sec:early}

Let us return to the first $k$ calls of a vertex oracle. For $k=o(d)$
the leading term of the squared error is the same as if the answers
were distinct orthogonal unit vectors. We verify here the three
estimates following Corollary~\ref{cor:visits}.

Fix $k_d=o(d)$ and put $\mu_d=\operatorname{tr}(S)/d$.
By Lemma~\ref{random}, $\tau_{k_d}(X,M)=o(1)$ in probability for
$M=A,\id_d$. Indeed, for any fixed $\xi>0$ sufficiently small,
the size $2s$ in the lemma eventually exceeds $k_d$.
Moreover, uniformly over the columns,
\[
 \norm{X_i}^2=1+o(1),\qquad \ip{AX_i}{X_i}=\mu_d+o(1)
\]
in probability. To see the second assertion, diagonalize $S$.
The centered quadratic form has the distribution of
$d^{-1}\sum_{j=1}^d\nu_j(g_j^2-1)$, where $1\le\nu_j\le L$
and the $g_j$ are independent standard Gaussians. Its fourth
moment is $O_L(d^{-2})$ by independence, so a union bound over
$m=\lceil\lambda d\rceil$ suffices. The first assertion follows
by taking all $\nu_j=1$.

For $1\le k\le k_d$ let $b_i=N_i(k)$. Since $0\in K$ with high
probability, summing the minimizing inequalities gives
\[
 0\ge\sum_{j=0}^{k-1}\ip{Az_j}{v_j}
 \ge \sum_{i=1}^m\binom{b_i}{2}\ip{AX_i}{X_i}
       -\tau_{k_d}(X,A)\norm b^2 .
\]
Here the first sum on the right counts pairs of visits to the same
column. For the other pairs we order the visited indices by one
uniformly chosen occurrence of each, independently, as in the proof
of Lemma~\ref{lem:individual}. Since $\mu_d\ge1$ and
$2\sum_i\binom{b_i}{2}=\norm b^2-k$, it follows that
$\norm b^2=k+o(k)$.

Finally, on any list of at most $k_d$ distinct columns both strict
triangles of the pairing matrix have norm $o(1)$. Thus for every
vector $b$ supported on at most $k_d$ indices,
\begin{equation}\label{sparse-isometry}
 \norm{Xb}^2=(1+o(1))\norm b^2,\qquad
 \ip{SXb}{Xb}=(\mu_d+o(1))\norm b^2 .
\end{equation}
Taking the actual counts and using $Xb=kx_k$ proves the assertions.
All the estimates hold in probability uniformly over $1\le k\le k_d$
and all runs with a vertex oracle.

\section{Changing the lengths of the generators}\label{sec:radial}

Projecting the Gaussian points along rays onto the boundary of a
convex body changes their lengths and may change the very first
answer of the LMO. To what extent do our estimates survive this
operation? We first allow the lengths to change by arbitrary
factors in a fixed interval, even if they are chosen after seeing
the sample.

Let $Y=X\Lambda$, where $\Lambda=\operatorname{diag}(t_1,\ldots,t_m)$
and $0<u\le t_i\le v$. Write $K_X=X\Delta_{m-1}$, $K_Y=Y\Delta_{m-1}$.
The map $b\mapsto\Lambda b$ takes $\B_1^m\cap\ker Y$ onto the
section of $\{c:\sum_i |c_i|/t_i\le1\}$ by $\ker X$. This body lies
between $u\B_1^m$ and $v\B_1^m$. Thus, using also
$Y^\top=\Lambda X^\top$, we obtain
\begin{equation}\label{radial-width}
 \frac uv w(X)\le w(Y)\le\frac vu w(X),\qquad
 \nu_Y\ge u\nu_X,\qquad \Xi_Y\le\frac v{u^2}\Xi_X .
\end{equation}
For $0\in K_X$, comparison of support functions gives
$uK_X\subset K_Y\subset vK_X$. Moreover, on each ordered list
the strict upper triangle of the pairing matrix is multiplied on
both sides by the corresponding restriction of $\Lambda$. Hence
\begin{equation}\label{radial-tau}
 \tau_{2s}(Y,M)\le v^2\tau_{2s}(X,M)\qquad(M\in\R^{d\times d}).
\end{equation}

\begin{prop}\label{prop:radial}
Fix $0<u\le v$. With probability at least $1-e^{-cd}$ under the assumptions of
Theorem~\ref{thm:gauss}, the upper bound \eqref{rate}, the comparisons in
\eqref{final-width} for vertex oracles and the visit bounds of
Corollary~\ref{cor:visits} and Theorem~\ref{thm:windows} hold simultaneously for
all $Y=X\Lambda$ with $u\le t_i\le v$. The constants may depend on $\lambda,L,u,v$.
Moreover, there exists $\eta=\eta(\lambda)>0$ such that the pointwise lower bound
in Theorem~\ref{thm:gauss} also holds whenever
\begin{equation}\label{close}
 \max_{1\le i\le m}|t_i/t-1|\le\eta\qquad\text{for some }t\in[u,v].
\end{equation}
\end{prop}
\begin{proof}
By~\eqref{random-width}, \eqref{good-geometry} and
\eqref{radial-width}, $w(Y)\asymp d^{-1/2}$, $\Xi_Y\le G$
and $cw(Y)\B_2^d\subseteq K_Y\subseteq 2v\B_2^d$ for fixed $G,c>0$.
As in the proof of Theorem~\ref{thm:windows}, we may assume that
$1/2\le\norm{X_i}^2\le2$ for all $i$. Thus the diagonal of
$Y^\top AY$ lies in $[u^2/2,2Lv^2]$. Take $\xi$ from
Lemma~\ref{lem:individual} for this interval. By Lemma~\ref{random}
applied to $A$ and~\eqref{radial-tau}, for some $2s\asymp d$,
\[
 \tau_{2s}(Y,J)\le\tau_{2s}(Y,A)
 \le v^2\tau_{2s}(X,A)\le\min\{\xi,1/(8G^2)\}.
\]
All these estimates hold simultaneously for every choice of the
factors. Proposition~\ref{prop:width} gives the upper bound and
the comparisons in~\eqref{final-width}. Applying~\eqref{fiber}
to the frequencies and to the counts in a window gives the bounds
of Corollary~\ref{cor:visits} and~\eqref{crude-count}, respectively,
just as in Section~\ref{sec:gauss}. Lemma~\ref{lem:individual} now
gives the visit estimates in every window.

The pointwise lower bound requires a separate argument, since
$\Lambda b$ need no longer have integer entries. On the event
of~\eqref{integer} and $\op X\le M=8\sqrt{\lambda+1}$, take
$\eta=a/(2M)$ with $a$ from~\eqref{integer}. Under~\eqref{close},
for every count vector $b$ of mass $1\le k\le d$,
\[
 \norm{Yb}\ge t\norm{Xb}-\op X\,\norm{(\Lambda-t\id_m)b}
 \ge t(a-M\eta)\norm b\ge \tfrac12 ua\sqrt k .
\]
Division by $k$ proves the assertion.
\end{proof}

\subsection{Radial projection onto the boundary of a convex body}

The additional requirement~\eqref{close} might appear restrictive. For radial
projections it will follow from concentration of just one scalar function of a
Gaussian vector.

Let $D$ be a convex body containing zero in its interior and let
\[
 p_D(x)=\inf\{t>0:x\in tD\}
\]
be its Minkowski functional. For $x\ne0$ the point $x/p_D(x)$ is the intersection
of the ray through $x$ with $\partial D$. We choose the direction of the ray
uniformly on the Euclidean sphere.

\begin{theorem}[Radial projections]\label{thm:radial}
Fix $0<r_0\le R_0$ and let $r_0\B_2^d\subseteq D\subseteq R_0\B_2^d$ be a
deterministic convex body. Under the assumptions of Theorem~\ref{thm:gauss}, put
\[
 Y_i=X_i/p_D(X_i),\qquad 1\le i\le m .
\]
Then the conclusions of Theorems~\ref{thm:gauss} and~\ref{thm:windows}, the
comparisons in \eqref{final-width} and the conclusions of
Corollary~\ref{cor:visits} hold with the columns $Y_i$ in place of $X_i$ and with
constants depending only on $\lambda,L,r_0,R_0$. They also hold for independent
points uniformly distributed in $\B_2^d$, with constants depending only on
$\lambda,L$.
\end{theorem}

In particular, choosing $D=\B_2^d$ replaces the Gaussian columns by independent
uniform points on the sphere. Thus setting all their lengths equal to one
preserves the order $\sqrt d$ of the FW constant as well as the estimates on the
number of visits.

For a general body $D$ one should distinguish the distribution in the theorem
from cone measure. The latter is obtained by projecting onto $\partial D$ a point
distributed uniformly \emph{in} $D$.

\begin{proof}
Let us verify~\eqref{close} for $t_i=1/p_D(X_i)$. By the two inclusions for $D$
and convexity,
\[
 \norm x/R_0\le p_D(x)\le\norm x/r_0,\qquad
 |p_D(x)-p_D(y)|\le\norm{x-y}/r_0 .
\]
For the last inequality use subadditivity, bounding the two differences by
$p_D(x-y)$ and $p_D(y-x)$, respectively. Symmetry of $D$ is immaterial here.

Let $m_D$ be a median of $p_D(X_1)$. By the chi-square tail bounds for
$d\norm{X_1}^2$, $1/(2R_0)\le m_D\le2/r_0$ for large $d$. The function $g\mapsto
p_D(g/\sqrt d)$ is $1/(r_0\sqrt d)$-Lipschitz. Applying the Gaussian
isoperimetric inequality of \citet[Theorem~3.1]{Borell} to its sublevel
and superlevel sets at
$m_D$ gives, for $\epsilon>0$,
\[
 \Prob\{|p_D(X_i)-m_D|>\epsilon\}
 \le 2\exp(-d r_0^2\epsilon^2/2).
\]
Take $\epsilon=\zeta m_D$, where $0<\zeta\le1/2$ and $\zeta/(1-\zeta)\le\eta$.
Summing over the $m$ columns, we see that with probability at least $1-e^{-cd}$
all the $t_i$ belong to $[r_0/3,4R_0]$ and differ from $t=1/m_D$ in relative
value by at most $\zeta/(1-\zeta)$. Proposition~\ref{prop:radial} now applies.

For the ball, take $Y_i=U_i^{1/d}X_i/\norm{X_i}$ with
independent uniform $U_i$ on $[0,1]$, independent of $X$. This
gives the uniform distribution by rotation invariance and volume
scaling. Since $\Prob\{U_i^{1/d}<1-\zeta\}=(1-\zeta)^d$, the
chi-square bounds give, with probability at least $1-e^{-cd}$,
\[
 \frac{1-\zeta}{1+\zeta}\le\frac{U_i^{1/d}}{\norm{X_i}}
 \le\frac1{1-\zeta}\qquad(1\le i\le m).
\]
For sufficiently small fixed $\zeta>0$ this gives~\eqref{close}
with $t=1$.
\end{proof}

For ellipsoids we can deal with cone measure as well. The simple observation here
is that a linear transformation of the domain can be transferred to the operator
defining the VI.

\begin{corollary}[Cone measure and volume on ellipsoids]\label{cor:ellipsoid}
Let $T$ be a deterministic invertible linear map with singular values in
$[r_0,R_0]$, where $0<r_0\le R_0$. Under the assumptions on $\lambda$ and $A$ in
Theorem~\ref{thm:gauss}, the conclusions of Theorem~\ref{thm:radial} hold for
$m=\lceil\lambda d\rceil$ independent points sampled either according to cone
measure on $\partial(T\B_2^d)$ or uniformly in $T\B_2^d$.
For both distributions the constants may depend on $\lambda,L,r_0,R_0$.
\end{corollary}
\begin{proof}
Write the sample as $TY_i$ with $Y_i$ uniform on the sphere or in the ball,
respectively. Indeed, $T$ multiplies volumes by $|\det T|$ and commutes with
projection along rays onto the corresponding boundaries. For the linear forms
used by the LMO we have
\[
 \ip{ATx}{Tv}=r_0^2\ip{\widetilde A x}v,\qquad
 \widetilde A=r_0^{-2}T^\top AT .
\]
The symmetric part of $\widetilde A$ dominates the identity and $\op{\widetilde
A}\le L(R_0/r_0)^2$. The positive factor $r_0^2$ leaves the minimizers unchanged.
Thus $T$ sets up a one-to-one correspondence between the runs for $\widetilde A$
and those for $A$ on the transformed domain. It preserves the vertex counts and
the kernel of the column matrix, and changes distances by factors in $[r_0,R_0]$.
The assertion follows by applying Theorem~\ref{thm:radial} to $\widetilde A$.
\end{proof}

\section{Two applications}\label{sec:apps}

Recall from Section~\ref{sec:intro-apps} that the same
run gives both a sequence of averages $x_k=Xp_k$ and a sequence
of empirical distributions $p_k$. We first consider the quality
of the approximation to zero and then the distance of the empirical
distribution to the set of equilibria.

\subsection{Approximation by arithmetic means}

Recall that in the approximate Carath\'eodory problem one is given a point in a
convex hull and wants to approximate it, within a prescribed accuracy $\eps$, by
a convex combination of as few vertices as possible. In the Euclidean setting,
for a hull of diameter $D$, \citet[Corollaries~5.1
and~5.3 of the preprint]{CP} give a bound of $O(D^2/\eps^2)$ on the number of vertices. If the
hull contains a ball of radius $r_{\mathrm{in}}$ about the target, their adaptive choice of
step sizes gives $O((D/r_{\mathrm{in}})^2\log(1/\eps))$ vertices.

Suppose now that all points must enter with equal weights
and that we may only append points to the list. How much do we
lose by having to use the same list for every $k$? Let
\[
 e_k(X)=\min_{i_1,\ldots,i_k\in\{1,\ldots,m\}}
 \left\|\frac1k\sum_{j=1}^k X_{i_j}\right\|_2,\qquad
 \bar x_{t,k}=\frac{z_{t+k}-z_t}{k}.
\]
In computing $e_k(X)$ we can start afresh for every $k$. A single
run of~\eqref{fw} attains this minimum up to a constant factor for
$k\le d$, even if we discard any initial part of the list.

\begin{corollary}\label{cor:approx}
Under the assumptions of Theorem~\ref{thm:gauss}, with probability at least
$1-e^{-cd}$, every run with a vertex oracle satisfies, for all $t\ge0$,
\[
 \frac c{\sqrt k}\le e_k(X)\le\norm{\bar x_{t,k}}\le\frac C{\sqrt k}
 \quad(1\le k\le d),\qquad
 \norm{\bar x_{t,k}}\le\frac{C\sqrt d}{k}\quad(k\ge d).
\]
For every $0<\eps\le1$, every block of length
$k\ge\lceil C'\min\{\eps^{-2},\sqrt d/\eps\}\rceil$ has mean of norm
at most $\eps$. The constants depend only on $\lambda,L$.
\end{corollary}
\begin{proof}
For $k\le d$, every count vector $b$ of mass $k$ satisfies
$\norm{Xb}\ge c\norm b\ge c\sqrt k$ by~\eqref{integer}. For the
counts in any window, Theorem~\ref{thm:windows} gives
$\norm b\le C\sqrt k$. Thus $\norm{\bar x_{t,k}}\le\op X\,\norm b/k$,
where $\op X\le8\sqrt{\lambda+1}$ except with exponentially small
probability by the proof of Lemma~\ref{random}. For $k\ge d$
use $\norm{z_{t+k}-z_t}\le2\kap(K,A)$ and Theorem~\ref{thm:gauss}.
Taking $C'\ge\max\{C^2,C\}$ gives the last assertion.
\end{proof}

For the first $k$ answers the approximation factor even
tends to one. Indeed, the minimum of $\norm b^2$ over count vectors
of mass $k\le d$ is $k$, attained at $k$ distinct indices. Hence
by~\eqref{sparse-isometry} and Section~\ref{sec:early},
$\sqrt k\,e_k(X)=1+o(1)$ and $\norm{x_k}/e_k(X)=1+o(1)$ in
probability, uniformly for $1\le k\le k_d=o(d)$ and all runs with
a vertex oracle.

\Needspace{10\baselineskip}
\subsection{Best responses in a population game}\label{sec:game}

Consider the population game of Section~\ref{sec:intro-apps}
with cost vector $c(p)=X^\top AXp$ at $p\in\Delta_{m-1}$. Although
the cost matrix need not be symmetric, the game is monotone, since
\[
 \ip{c(p)-c(q)}{p-q}
 =\ip{AX(p-q)}{X(p-q)}\ge\norm{X(p-q)}^2.
\]
In the payoff convention of \citet[Section~2.2]{HS}, the mapping $-c$ thus defines a stable game.

For $0\in K$, let $q\in\Delta_{m-1}$ satisfy $Xq=0$.
At equilibrium $p$, every strategy used with positive mass has
minimum cost. Thus $0\le\ip{c(p)}{q-p}\le-\norm{Xp}^2$. Conversely,
all costs vanish if $Xp=0$. Hence the equilibrium aggregate is
unique and the set of equilibrium distributions is
$\mathcal E=\Delta_{m-1}\cap\ker X$. For $0\in\operatorname{int}K$
there is an equilibrium with full support. Indeed, for each $i$
we can represent a small negative multiple of $X_i$ in $K$ and
thus represent zero with positive weight on $X_i$. Average these
representations. Since $m>d+1$, a small displacement in a nonzero
direction in $\ker X$ orthogonal to the all-ones vector gives a
second equilibrium.

Starting at $p_0\in\Delta_{m-1}$ we form the empirical distributions
of pure best responses by setting
\begin{equation}\label{eq:br}
 i_k\in\argmin_{1\le i\le m} c_i(p_k),\qquad
 p_{k+1}=\frac{k}{k+1}p_k+\frac1{k+1}\mathbf e_{i_k},\qquad k\ge0,
\end{equation}
where $\mathbf e_i$ is the $i$th unit vector in $\R^m$. Multiplication by $X$
gives exactly~\eqref{fw} with $x_k=Xp_k$ and $v_k=X_{i_k}$. For a
window of $k$ responses starting at time $t$ let
\[
 p_{t,k}=\frac1k\sum_{j=t}^{t+k-1}\mathbf e_{i_j},\qquad
 Xp_{t,k}=\bar x_{t,k}.
\]
Thus $p_{0,k}=p_k$. Even when we observe only a window,
each response after the first is to the empirical distribution of
\emph{all} preceding choices. To pass from $Xp_{t,k}$ to $p_{t,k}$
we prove an estimate valid for every population state.

\begin{corollary}\label{cor:game}
Under the assumptions of Theorem~\ref{thm:gauss}, with probability at least
$1-e^{-cd}$,
\begin{equation}\label{eq:eb-game}
 \operatorname{dist}_2(p,\mathcal E)\asymp_\lambda\norm{Xp}
 \qquad(p\in\Delta_{m-1}).
\end{equation}
On the same event, every sequence of pure best responses in~\eqref{eq:br}
satisfies, simultaneously for all $t\ge0$,
\[
 \operatorname{dist}_2(p_{t,k},\mathcal E)
 \asymp_{\lambda,L} k^{-1/2}\quad(1\le k\le d),\qquad
 \operatorname{dist}_2(p_{t,k},\mathcal E)
 \le C_{\lambda,L}\sqrt d/k\quad(k\ge d).
\]
Moreover, the estimates \eqref{visits} and \eqref{visits-windows} hold for the
counts of the pure strategies chosen.
\end{corollary}
\begin{proof}
Let~\eqref{good-geometry} hold and put $r_{\mathrm{in}}=r_\lambda w(X)$. Given
$p\in\Delta_{m-1}$ with $a=\norm{Xp}>0$, consider the point on the ball of radius
$r_{\mathrm{in}}$ in the direction opposite to $Xp$. Since the ball belongs to $K$, we can
choose $q\in\Delta_{m-1}$ with $Xq=-r_{\mathrm{in}} Xp/a$. The segment joining $p$ and $q$
therefore contains the equilibrium
\[
 p^*=\frac{r_{\mathrm{in}} p+a q}{r_{\mathrm{in}}+a}\in\mathcal E.
\]
Estimating $\norm{p-q}$ just by the diameter of the simplex would introduce a
factor of order $1/r_{\mathrm{in}}$ into the error bound. Instead apply~\eqref{fiber} to
$p-q$. Since $\lVert p-q\rVert_1\le2$ and $\norm{X(p-q)}=r_{\mathrm{in}}+a$, we get
\[
 \norm{p-p^*}=\frac a{r_{\mathrm{in}}+a}\norm{p-q}
 \le\frac a{r_{\mathrm{in}}+a}\big(2w(X)+\Xi(r_{\mathrm{in}}+a)\big)
 \le (2/r_\lambda+G_\lambda)a .
\]
For $a=0$ the assertion is immediate. In the other direction, $\norm{Xp}\le\op
X\norm{p-p^*}$ for every $p^*\in\mathcal E$, and $\op X\le8\sqrt{\lambda+1}$
except with probability $e^{-c_\lambda d}$ by the proof of Lemma~\ref{random}.
This proves~\eqref{eq:eb-game}.

To apply Corollary~\ref{cor:approx} to \emph{every} sequence of pure
best responses, we still need to know that all the columns are vertices. In fact, with
probability at least $1-e^{-c_\lambda d}$, each $X_i$ is exposed by the linear
form $\ip{X_i}{\cdot}$. Indeed, by the chi-square tail bound we have
$\min_i\norm{X_i}\ge1/2$ with this probability. Conditional on $X_i$, for $j\ne
i$ the random variable $\ip{X_i}{X_j}$ is centered Gaussian with variance
$\norm{X_i}^2/d$. On $\{\norm{X_i}\ge1/2\}$ the conditional probability of
$\ip{X_i}{X_j}\ge\norm{X_i}^2$ is at most $e^{-d/8}$. Summing over ordered pairs
proves the assertion. We may therefore apply Corollary~\ref{cor:approx}
to $\bar x_{t,k}=Xp_{t,k}$ and use~\eqref{eq:eb-game}. The estimates
on the counts follow from Theorem~\ref{thm:windows}.
\end{proof}

Thus in every block of $d$ consecutive best responses the empirical
distribution is at distance of order $d^{-1/2}$ from the equilibrium
set, and a positive fraction of the $m$ strategies occur in the block.

\Needspace{10\baselineskip}
\section{Concluding remarks and open questions}\label{sec:conclusion}

For arbitrary centers, Theorem~\ref{main} gives a polynomial bound on
the FW constant under Gaussian perturbations. For $m=\lceil\lambda d\rceil$
centered Gaussian points as in Theorem~\ref{thm:gauss}, with high
probability every run with a vertex oracle satisfies
\[
 \kappa(\mathbf x)\asymp_{\lambda,L}\kap(K,A)
 \asymp_{\lambda,L}1/w(X)\asymp_{\lambda,L}\sqrt d.
\]
Thus every vertex oracle attains the worst-case order of the FW constant.
By Theorem~\ref{thm:windows}, the number of distinct vertices visited
in every block of $k$ calls is of order $\min\{k,d\}$.

\Needspace{8\baselineskip}
\paragraph{Dependence on the perturbation.}
Fix $\lambda>2$, $0<\sigma\le1$ and a deterministic $A$ satisfying
\eqref{op} with fixed $L$. Among all configurations of $\lceil\lambda
d\rceil$ centers in $\B_2^d$, how large can the median of $\kap(K,A)$ be?
For arbitrary centers the bounds following Theorem~\ref{main} give
$O(d^3)$ for symmetric $A$ and $O(d^{3q_L+3})$ otherwise. When all the
centers vanish, scaling Theorem~\ref{thm:gauss} by $\sigma$ gives order
$\sigma\sqrt d$. A second
question concerns the expectation. Is the upper tail integrable uniformly in the
centers? A polynomial bound in $1/\delta$ of the form obtained here leaves this
question open.

\paragraph{Other distributions.}
For a point drawn according to cone measure on $\partial D$,
integration in polar coordinates shows that the density of its
direction $\theta$ relative to uniform spherical measure is
proportional to $p_D(\theta)^{-d}$. Even for bounded $R_0/r_0$,
the ratio of the largest to the smallest density can thus grow
exponentially in $d$.

Do the estimates in Theorems~\ref{thm:gauss} and~\ref{thm:windows}
extend to points chosen independently according to cone measure
on the boundary of an $\ell_p$-ball? For $1\le p<2$ there is an
obstruction to the probability estimate in Theorem~\ref{thm:gauss}
already at the first call to the LMO.

Indeed, fix $1\le p<2$ and $\lambda>2$, and let
$\Theta_1,\ldots,\Theta_m$ be independent random vectors
distributed according to cone measure on $\partial\B_p^d$,
where $m=\lceil\lambda d\rceil$. Put
\[
 b_{p,d}:=\left(\E\norm{\Theta_1}^2\right)^{1/2},
 \qquad Y_i:=\frac{\Theta_i}{b_{p,d}},
 \qquad K:=\conv\{Y_1,\ldots,Y_m\}.
\]
Thus $\E\norm{Y_i}^2=1$, as in our Gaussian model.
Under cone measure the $p$th powers of the absolute coordinates
of $\Theta_1$ have the Dirichlet distribution with all parameters
equal to $1/p$. Indeed, for a uniform point in $\B_p^d$ the
substitution $s_j=|x_j|^p$ gives a density proportional to
$\prod_{j=1}^d s_j^{1/p-1}$ on $\{s\ge0:\sum_j s_j\le1\}$.
Projection onto $\partial\B_p^d$ divides the $s_j$ by their sum.
Taking the moment of order $2/p$ of the first coordinate of the
Dirichlet vector, we obtain
\[
 b_{p,d}^2
 =d\,\frac{\Gamma(3/p)\Gamma(d/p)}
          {\Gamma(1/p)\Gamma((d+2)/p)}
 \sim M_p(2)d^{1-2/p},\qquad
 M_p(2)=p^{2/p}\frac{\Gamma(3/p)}{\Gamma(1/p)},
\]
where $\Gamma$ denotes Euler's gamma function.
By \citet[Theorem~D~(2) of the preprint]{KPT2021}, with $q=2$
and $W_d=0$ for cone measure, $d^{1/p-1/2}\norm{\Theta_1}$ satisfies
a large deviation principle with speed $d^{p/2}$ and rate function
$(x^2-M_p(2))^{p/2}/p$ for $x\ge\sqrt{M_p(2)}$. Since
$d^{1/p-1/2}b_{p,d}\to\sqrt{M_p(2)}$ and the rate function is
continuous and strictly increasing above this point, for every
fixed $C>1$ we have
\[
 -\log\Prob\{\norm{Y_1}>C\}\asymp_{p,C}d^{p/2}.
\]

On the event that $0\in K$, we have $x^*=0$.
Starting the FW algorithm at $x_0=0$, the LMO may return
any vertex of $K$ on its first call, since $Ax_0=0$.
In particular, choosing a vertex of maximal Euclidean norm
and recalling that $\gamma_0=1$, we obtain
\[
 \norm{x_1}=\max_{1\le i\le m}\norm{Y_i}.
\]
The distribution of each $Y_i$ is centrally symmetric and assigns
zero mass to every hyperplane through the origin. Hence, by the
formula of \citet{Wendel},
$\Prob\{0\notin K\}\le e^{-c_\lambda d}$.
Consequently, for every fixed $C>1$ and all sufficiently
large $d$,
\[
 \Prob\big\{0\in K,\ \exists\text{ a run with }
                   \norm{x_1}>C\big\}
 \ge \Prob\{\norm{Y_1}>C\}-e^{-c_\lambda d}
 \ge e^{-C_{p,C}d^{p/2}}
\]
for some constant $C_{p,C}>0$. Since $p/2<1$, the upper
bound in~\eqref{rate} cannot hold simultaneously for all
runs with probability at least $1-e^{-cd}$ for any fixed
$c>0$.

This argument uses only the first call and gives no obstruction
to the visit estimates of Theorem~\ref{thm:windows}. To separate
the effect of a single long generator from that of the subsequent
choices, fix $C>1$ and condition on $\max_i\norm{Y_i}\le C$.
Does~\eqref{rate} then hold simultaneously for all runs with
conditional probability at least $1-e^{-cd}$, with constants
depending only on $p,\lambda,L$ and $C$?

More generally, for fixed $1\le p<\infty$, do the distance and
visit estimates hold with probability tending to one as $d\to\infty$?
For $1\le p<2$, is $\exp(-c d^{p/2})$ the correct order of the
failure probability for the unconditional upper bound in~\eqref{rate}?

\paragraph{Pointwise estimates after rescaling.}
In Proposition~\ref{prop:radial} we may multiply the columns by arbitrary factors
bounded above and bounded away from zero without changing the order of
$\kap(K,A)$ or, for vertex oracles, that of $\kappa(\mathbf x)$. Does this
freedom extend to the lower estimate on $\norm{x_k}$ at every $1\le k\le d$? In
particular, could one use knowledge of $X$ to choose the radii so as to obtain a
substantially smaller average at some such time?

\paragraph{The dependence on $\lambda$.}
The upper bound on $\sqrt d\,w(X)$ in~\eqref{random-width} is uniform for
$2<\lambda\le3$. The lower estimate on the inradius in Section~\ref{sec:gauss},
however, deteriorates as $\lambda\downarrow2$. How does $\kap(K,A)/\sqrt d$
depend on $\lambda-2$?

\paragraph{The transition at time $d$.}
Even for fixed $\lambda$, does $d^{-1/2}\kappa(\mathbf x)$ converge in
probability to a deterministic limit? Consider, for instance, even $d$ and
$A=\id_d+\tau J_0$ with $J_0$ deterministic, orthogonal and skew-symmetric, and
$\tau$ fixed. On the event $0\in K$, start at $x_0=0$ and use a prescribed rule
for selecting a minimizing vertex.

In this example $k\norm{x_k}^2\to1$ in probability for $k=o(d)$ by
Section~\ref{sec:early}, while $\norm{x_k}^2=O(d/k^2)$ for $k\ge d$ with high
probability by Theorem~\ref{thm:gauss}. To describe the transition, is there a
deterministic function $\Phi_{\lambda,\tau}$ such that for every fixed $t>0$,
\[
 \frac d2\norm{x_{\lfloor td\rfloor}}^2
 \longrightarrow \Phi_{\lambda,\tau}(t)
 \qquad\text{in probability as }d\to\infty?
\]
If such a profile exists, then $2t\Phi_{\lambda,\tau}(t)\to1$ as
$t\downarrow0$. Indeed, given $t_n\downarrow0$, choose even
$d_n\uparrow\infty$ with $d_nt_n\ge n$ so that for
$k_n=\lfloor t_nd_n\rfloor$ the difference
$\tfrac{d_n}{2}\norm{x_{k_n}}^2-\Phi_{\lambda,\tau}(t_n)$ exceeds
$1/n$ in absolute value with probability at most $1/n$.
Since $k_n=o(d_n)$ and $k_n/(d_nt_n)\to1$, Section~\ref{sec:early}
gives $d_nt_n\norm{x_{k_n}}^2\to1$ in probability. Hence
$2t_n\Phi_{\lambda,\tau}(t_n)\to1$.

\section*{Acknowledgements}
Tobias Harks acknowledges funding from the Deutsche Forschungsgemeinschaft
(DFG, German Research Foundation) under project number~543678993.
Joscha Prochno acknowledges funding from the Deutsche Forschungsgemeinschaft
(DFG, German Research Foundation) under project number~516672205.

\section*{Declaration of AI assistance}
During the preparation of this manuscript, the authors used
ChatGPT (OpenAI) to assist with literature searches and the
development and verification of mathematical arguments.
The authors subsequently refined both the arguments and the
exposition and take full responsibility for the content of
the manuscript.

\Needspace{10\baselineskip}
\begingroup
\small
\setlength{\emergencystretch}{2em}
\fontsize{10}{11.1}\selectfont
\setlength{\bibsep}{.6pt plus .15pt minus .15pt}
\bibliographystyle{abbrvnat}
\bibliography{FW_High_Dimensional_Geometry}
\endgroup
\end{document}